\documentclass[11pt,a4paper,reqno]{amsart}
\usepackage[T1]{fontenc}
\usepackage{lmodern,microtype}
\usepackage[top=29mm,bottom=29mm,left=32mm,right=32mm]{geometry}
\usepackage{mathtools,amssymb,booktabs,needspace}
\usepackage{mathrsfs}
\usepackage[unicode,hidelinks,bookmarksnumbered]{hyperref}
\hypersetup{pdftitle={A Weighted First Moment of Kloosterman Sums over Products of Three Distinct Primes},pdfsubject={Analytic number theory}}
\newtheorem{theorem}{Theorem}[section]
\newtheorem{corollary}[theorem]{Corollary}
\newtheorem{lemma}[theorem]{Lemma}
\newtheorem{proposition}[theorem]{Proposition}
\numberwithin{equation}{section}
\newcommand{\F}{\mathbb F}
\newcommand{\e}{\mathrm e}
\newcommand{\cA}{\mathcal A}
\newcommand{\cB}{\mathcal B}
\newcommand{\cE}{\mathcal E}
\newcommand{\cM}{\mathcal M}
\newcommand{\cR}{\mathcal R}
\newcommand{\cS}{\mathcal S}
\newcommand{\cT}{\mathcal T}
\newcommand{\cV}{\mathcal V}
\newcommand{\EE}{\mathbb E}
\newcommand{\PP}{\mathbb P}
\newcommand{\one}{\mathbf 1}
\DeclareMathOperator{\supp}{supp}
\DeclareMathOperator{\sgn}{sgn}
\DeclareMathOperator{\vol}{vol}
\DeclareMathOperator{\Tr}{Tr}
\DeclareMathOperator{\Frob}{Frob}
\DeclareMathOperator{\Sym}{Sym}
\DeclareMathOperator{\Swan}{Swan}
\newcommand{\SL}{\mathrm{SL}}

\title[A weighted first moment of Kloosterman sums]{A Weighted First Moment of Kloosterman Sums\\ over Products of Three Distinct Primes}
\author[]{Hongze Li and Mingxuan Zhong}
\address{School of Mathematical Sciences, Shanghai Jiao Tong University, 800
Dongchuan Road, Shanghai 200240, China}
\email{lihz@sjtu.edu.cn, zhong2357@sjtu.edu.cn}
\date{}
\begin{document}

\begin{abstract}
Let $K(n)=S(1,1;n)/\sqrt n$ be the normalized Kloosterman sum.
We construct nonnegative weights $w_X(n)$ supported on integers
$n\in(X,2X]$ that are products of three distinct primes.
We prove that, as $X\to\infty$,
\[
 \sum_n w_X(n)K(n)=o\left(\sum_n w_X(n)|K(n)|\right).
\]
It follows that $K(n)$ changes sign infinitely often as $n$ runs
through products of three distinct primes.
\end{abstract}
\maketitle

\section{Introduction}\label{sec:introduction}

\subsection{Background}
Kloosterman sums occur in Poincaré's work on modular functions
\cite{Poincare}. Kloosterman \cite{Kloosterman} used them to study
the number of representations of an integer by a positive definite
quadratic form in four variables.
For $a,b\in\mathbb Z$ and an integer $n\ge2$, write
\[
 S(a,b;n)=\sum_{x\bmod n}^{*}\e_n(ax+b\bar x),\qquad
 K(n)=\frac{S(1,1;n)}{\sqrt n},
\]
where $\e(t)=\exp(2\pi i t)$ and $\e_n(t)=\e(t/n)$. The star restricts
the sum to the reduced residue classes modulo $n$, and $\bar x$ denotes
the inverse of $x$ modulo $n$. Replacing $x$ by $-x$ shows that
$S(a,b;n)$ is real.

For a prime $p\nmid a$, Weil's bound \cite{Weil} gives
$|S(1,a;p)|\le2\sqrt p$. How are the values of $S(1,a;p)/\sqrt p$
distributed in $[-2,2]$ when $a$ is fixed and $p$ varies?
Katz's horizontal Sato--Tate conjecture
\cite[Conjecture~1.2.5]{KatzExp} asserts that for each fixed nonzero
integer $a$ and each interval $I\subseteq[-2,2]$,
\[
 \lim_{X\to\infty}\frac{1}{\pi(X)}
 \#\{p\le X:p\nmid a,\ S(1,a;p)/\sqrt p\in I\}
 =\frac1{2\pi}\int_I\sqrt{4-t^2}\,dt,
\]
where $\pi(X)$ denotes the number of primes up to $X$.

For $a=1$, this predicts density $1/2$ for each sign of $K(p)$ among
the primes. Even the weaker assertion that $K(p)$ takes both signs
infinitely often is open.

One may relax the primality condition and consider squarefree moduli
with a bounded number of prime factors. Fouvry and Michel
\cite{FMSigns} proved that $K(n)$ takes both signs infinitely often
on such moduli with at most $23$ prime factors. Sivak-Fischler
\cite{Sivak} reduced $23$ to $18$, Matomäki \cite{Matomaki} to $15$,
and Xi \cite{XiTen,XiSeven} to $10$ and then $7$. Zhang and Zhong
\cite{ZhangZhong}, Xiao \cite{Xiao}, and Xiao and Li \cite{XiaoLi}
obtained the bounds $6$, $5$ and $4$, respectively.
Recently, Liu \cite[Theorem~1.1]{Liu}, Matomäki and Xi
\cite[Theorem~1.1]{MX}, and Hu, Liu and Zhang \cite[Theorem~1]{HLZ}
each proved that, for $\sigma=\pm1$,
\[
 \#\{X<n\le2X:\mu^2(n)=1,\ \omega(n)\le3,\ \sigma K(n)>0\}
 \gg\frac{X}{\log X}.
\]
This estimate counts moduli with one, two or three prime factors
together. For products of exactly three distinct primes, the conjecture
of Fouvry, Kowalski, Michel and Sawin \cite[Conjecture~12.12]{FKMS}
predicts that each sign has density $1/2$.

To detect both signs, one can compare the sums of $K(n)$ and $|K(n)|$
with the same nonnegative weights. On squarefree moduli, for example,
\[
 \left|\sum_{2\le n\le X}\mu^2(n)K(n)\right|\ll X^{3/4+o(1)},
 \qquad
 \sum_{2\le n\le X}\mu^2(n)|K(n)|
 \asymp X(\log X)^{8/(3\pi)-1}.
\]
The first estimate follows from El Abdalaoui, Shparlinski and Steiner
\cite[Theorem~2.6]{ESS} and the second from Xi
\cite[Theorem~1.2]{XiMoments}. For weighted absolute moments see
also Jiang and Lau \cite[Theorem~3.8 and Corollary~4.1]{JL}.

With a smooth cutoff and a product of two upper bound sieve weights,
Matomäki and Xi \cite[p.~4]{MX} obtain a bound of order $X/(\log X)^2$
for the signed first moment. These weights still admit moduli with
more than three prime factors.

In previous work, we \cite[Theorem~2.2]{LZ} considered a fixed finite family
of non-CM holomorphic newforms with trivial nebentypus. At selected
prime divisors of $n$ we required the corresponding Hecke eigenvalues
to be small. For $x_n=2^{-\omega(n)}K(n)$ we constructed nonnegative
weights $w(n)$ on squarefree moduli such that
\[
 \sum_n w(n)x_n=o\left(\sum_n w(n)|x_n|\right),\qquad
 \sum_n w(n)|x_n|\asymp\sum_n w(n).
\]
Our little-$o$ estimate imposes no fixed bound on $\omega(n)$.
For bounded $\omega(n)$ we obtained a count for each sign
\cite[Corollary~5.4]{LZ}.

\subsection{Main results}
Here we drop information on Hecke eigenvalues and prove a little-$o$
estimate for the weighted first moment of $K(n)$ with the sum
restricted to products of exactly three distinct primes. Put
\[
 \cT(X)=\{n=p_1p_2p_3:X<n\le2X,\ p_1<p_2<p_3\text{ are primes}\}.
\]
\begin{theorem}\label{thm:main}
For each sufficiently large $X$ there are nonnegative weights $w_X(n)$
supported on $\cT(X)$ with the following properties. Apart from the
normalizing factor $X/\log X$, the weights are determined by primality
conditions, congruences and counts of integer solutions. Their
construction is independent of the values of $K(n)$. Write
\[
 W_X=\sum_n w_X(n),\qquad T_X=\sum_n w_X(n)K(n),\qquad
 A_X=\sum_n w_X(n)|K(n)|.
\]
As $X\to\infty$,
\begin{equation}\label{eq:main}
 W_X=\frac X{\log X},\qquad A_X\asymp\frac X{\log X},\qquad
 \frac{|T_X|}{A_X}\longrightarrow0.
\end{equation}
For $\sigma=\pm1$ we have
\begin{equation}\label{eq:signmass}
 \sum_{\sigma K(n)>0}w_X(n)=\left(\frac12+o(1)\right)W_X,\qquad
 \sum_{\sigma K(n)>0}w_X(n)|K(n)|=\left(\frac12+o(1)\right)A_X.
\end{equation}
Moreover,
\begin{equation}\label{eq:max}
 \#\supp w_X\ll\frac{X}{(\log X)^2},\qquad
 \log X\ll\max_n w_X(n)=X^{o(1)}.
\end{equation}
There is a function $R=R(X)$ with $R\to\infty$ and $R=X^{o(1)}$
such that, with $Y=(\lfloor X\rfloor/R)^{1/2}$, every $n$ with
$w_X(n)>0$ has the form
\begin{equation}\label{eq:shape}
 n=rPQ,\qquad R\le r\le1.04R,\qquad Y<P,Q\le1.08Y,\qquad P\ne Q,
\end{equation}
where $r,P,Q$ are primes.
\end{theorem}

The proportions in \eqref{eq:signmass} refer to weighted sums.
Using the upper bound for the largest weight in \eqref{eq:max},
we can also count distinct moduli of each sign.

\begin{corollary}[Sign changes for products of three primes]\label{cor:sign}
There is an absolute constant $c>0$ such that, for every fixed $\eta>0$
and all sufficiently large $X$,
\[
 \#\{n\in\cT(X):\sigma K(n)\ge c\}\ge X^{1-\eta}
 \qquad(\sigma=\pm1).
\]
The moduli may be taken to satisfy \eqref{eq:shape}. In particular,
$K(n)$ takes both signs infinitely often on products of three distinct
primes.
\end{corollary}

To obtain a positive lower bound for each sign, Liu
\cite[(10) and Appendix~A]{Liu}, Matomäki
and Xi \cite[\S8]{MX}, and Hu, Liu and Zhang
\cite[(7.48)--(7.49)]{HLZ} compare explicit bounds for sieve integrals.
One advantage of our method is that we need no numerical evaluation
of sieve integrals. The support of $w_X$ already lies in $\cT(X)$.
Thus for $\sigma=\pm1$ the contribution of the moduli with
$\sigma K(n)>0$ to $A_X$ is $(A_X+\sigma T_X)/2$, which is
asymptotic to $A_X/2$ by \eqref{eq:main}.

\subsection{Notation}
The letters $p,q,r,\ell,P,Q$ denote primes unless otherwise indicated.
We write $\mu$ for the Möbius function, $\varphi$ for Euler's function
and $\omega(n)$ for the number of distinct prime factors of $n$.
We denote the greatest common divisor and the least common multiple of
$d,e$ by $(d,e)$ and $[d,e]$, respectively. Put
$\mathcal U_m=(\mathbb Z/m\mathbb Z)^\times$ and
$\F_p=\mathbb Z/p\mathbb Z$. In $\F_p$ we write $a/b$ for $ab^{-1}$
when $b\ne0$. For $z\in\F_p^\times$ put
\[
 J_p(z)=p^{-1/2}S(1,z;p),\qquad
 Z_p(z)=p^{-1/2}S(z^{-1},z^{-1};p).
\]
We write $\one_E$ for the indicator of $E$ and $\sgn t$ for the sign
of $t$, with $\sgn 0=0$. We use $\EE$ and $\PP$ for expectation and
probability. Averages over finite sets are uniform unless otherwise
specified. We write $|\mathcal D|$ for the cardinality of a finite set
$\mathcal D$ and take $\ell^2$ norms with respect to counting measure.

All logarithms are natural except that $\log_2$ denotes the logarithm
to base $2$. We use $F\ll G$ and $F=O(G)$ interchangeably, and write
$F\asymp G$ if $F\ll G$ and $G\ll F$. Subscripts indicate dependence
on fixed parameters. The positive constant $C$ may vary from line to line.

\section{Construction of the weights}\label{sec:construction}

We shall form products $rP_vP_w$ in which $P_v$ and $P_w$ are prime
values of two linear forms at the same pair $(U,V)$. The small prime
$r$ will divide $V$. We group the products according to the value of
$M=r\det(v,w)$. As we shall see in \eqref{eq:crt}, for fixed $M,U,V$
the factor modulo $P_v$ then depends only on $v$ and the factor modulo
$P_w$ only on $w$.

\subsection{Two families of linear forms}
Let $A\ge100$ be an integer. List the primes in $[A,1.04A]$ in increasing
order, omitting the last one if their number is odd. Let $\cA$ consist
of the first half of the list and $\cB$ of the second half. Write
$m=|\cA|=|\cB|$ and consider only $A$ for which $m\ge1$. Put
\[
 W=\prod_{c\in\cA\cup\cB}c,\qquad k=A^{10}\varphi(W).
\]
By the prime number theorem,
\begin{equation}\label{eq:aprimes}
 m\sim\frac{0.02A}{\log A},\qquad
 \log W\le2m\log(1.04A)\ll A.
\end{equation}
For an integer $R\ge2^{A^4}$, put
\[
 \cR=\{r\text{ prime}:R\le r\le1.04R\},\qquad
 J=\prod_{r\in\cR}r,\qquad H=(2R)^k.
\]
For $c\in\cA\cup\cB$ let
\[
 \cV_c=\{(c,t):t=ch+i,\ 0\le h<H,\ 1\le i<c,\ (t,W)=1\},
\]
where $h,i$ are integers. We shall use the coefficient vectors in
$\cV_{\cA}=\bigcup_{a\in\cA}\cV_a$ and
$\cV_{\cB}=\bigcup_{b\in\cB}\cV_b$ as the left and right vertices
of a bipartite graph, respectively. Write
\[
 \cV=\cV_{\cA}\cup\cV_{\cB},\qquad D=|\cV|,\qquad
 P_v(U,V)=cU+tV\quad(v=(c,t)\in\cV).
\]

For $v=(c,t)$ and $w=(b,s)$ the determinant of the two coefficient
vectors is
\[
 \det(v,w)=\begin{vmatrix}c&t\\ b&s\end{vmatrix}=cs-bt.
\]
Since $c\mid W$ and $(t,W)=1$, we have $(c,t)=1$. Similarly
$(b,s)=1$. If $cs=bt$, it follows that $c\mid b$ and $b\mid c$.
Hence $c=b$ and then $t=s$, so $v=w$. Also
$0<t<cH$ and $0<s<bH$, so $|cs-bt|<2cbH$. Hence
\begin{equation}\label{eq:dets}
 0<|\det(v,w)|<3A^2H\qquad(v,w\in\cV,\ v\ne w).
\end{equation}

\subsection{The choice of determinants}
For $v=(a,t)$ on the left and $w=(b,s)$ on the right, eliminating $U$
gives
\[
 aP_w-bP_v=(as-bt)V.
\]
We group the triples $(r,v,w)$ according to the value of $M=r(as-bt)$.
To bound the number of edges at a given vertex, we shall choose $M$ so
that each reduced residue class modulo $W$ contains exactly $A^{10}$
of the quotients $M/r$ with $r\in\cR$ and $r\mid M$.

Let $\cM$ be the set of integers
\begin{equation}\label{eq:Mdef}
 \begin{gathered}
 M=l\prod_{r\in\cS}r,\qquad
 1\le l\le R/4,\quad (l,W)=1,\quad \cS\subseteq\cR,\\
 \#\{r\in\cS:r\equiv u\pmod W\}=A^{10}
       \qquad(u\in\mathcal U_W),
 \end{gathered}
\end{equation}
where $l$ is an integer. Put $B=|\cM|$. Since $l\le R/4$ and every
prime in $\cR$ is at least $R$, no prime in $\cR$ divides $l$. Thus
$\cS=\{r\in\cR:r\mid M\}$, so $M$ determines both $\cS=\cS(M)$
and $l$. All primes in $\cR$ are coprime to $W$, whence
$|\cS(M)|=A^{10}\varphi(W)=k$. For $r\in\cS(M)$ put $d_r=M/r$. Then
\begin{equation}\label{eq:dbound}
 0<d_r\le\tfrac14 R(1.04R)^{k-1}\le H/4,\qquad M<RH.
\end{equation}
Fix $M$ and $u\in\mathcal U_W$. Since $rd_r=M$ and $(M,W)=1$,
we have
\[
 d_r\equiv u\pmod W\quad\Longleftrightarrow\quad
 r\equiv Mu^{-1}\pmod W.
\]
The class on the right is a reduced residue class modulo $W$. Hence
by \eqref{eq:Mdef},
\begin{equation}\label{eq:uniform-d}
 \#\{r\in\cS(M):d_r\equiv u\pmod W\}
 =A^{10}=\frac{k}{\varphi(W)}\qquad(u\in\mathcal U_W).
\end{equation}

For each $M\in\cM$ we form a bipartite graph with vertex classes
$\cV_{\cA}$ and $\cV_{\cB}$. For $r\in\cS(M)$ we join $v=(a,t)$
to $w=(b,s)$ by an edge with label $r$ if
\begin{equation}\label{eq:det}
 as-bt=d_r.
\end{equation}
For fixed $M$, the vertices $v$ and $w$ determine the label $r=M/(as-bt)$.
We record the edge as $(M,r,v,w)$. Let $\cE$ be the set of all
such quadruples as $M$ varies and put
$E=|\cE|$. Write $\deg_M(v)$ for the number of edges incident to $v$
in the graph for $M$.

\begin{lemma}\label{lem:count}
For all sufficiently large $A$ and every integer $R\ge2^{A^4}$, we have
\begin{equation}\label{eq:count}
 mAH\le D\le2.1mAH,\quad
 0.9Bm^2kH\le E\le Bm^2kH,\quad
 \deg_M(v)\le\frac{mk}{A-1}.
\end{equation}
The last bound holds for every $M\in\cM$ and $v\in\cV$.
\end{lemma}

\begin{proof}
For fixed $c$ and $1\le i<c$, we have $c\nmid ch+i$. For every other
prime $\ell\mid W$, the congruence $ch+i\equiv0\pmod\ell$ excludes
one residue class of $h$ modulo $\ell$. Thus the number of integers
$0\le h<H$ excluded by the condition $(ch+i,W)=1$ is at most
\[
 \Delta=\sum_{\substack{\ell\mid W\\ \ell\ {\rm prime}}}
           (H/\ell+1)
 \le2m(H/A+1)\ll H/\log A
\]
by \eqref{eq:aprimes}. Summing over $i$ and the $2m$ choices of $c$
gives
\[
 2m(A-1)(H-\Delta)\le D\le2m\cdot1.04AH.
\]
This proves the bounds for $D$.

We next count the edges for fixed $M,r,a,b$. Write $t=ah+i$ and
$s=bh'+j$. Reducing \eqref{eq:det} modulo $a$ and $b$ gives
\begin{equation}\label{eq:res}
 i\equiv-d_rb^{-1}\pmod a,\qquad j\equiv d_ra^{-1}\pmod b.
\end{equation}
Since $(d_r,W)=1$, these congruences determine unique integers
$1\le i<a$ and $1\le j<b$. They also give $ab\mid d_r+bi-aj$.
Substituting for $t,s$ in \eqref{eq:det}, we obtain
$ab(h'-h)=d_r+bi-aj$, or equivalently
\begin{equation}\label{eq:shift}
 h'=h+L_{ab,r},\qquad
 L_{ab,r}=\frac{d_r}{ab}+\frac ia-\frac jb\in\mathbb Z.
\end{equation}
By \eqref{eq:dbound}, $|L_{ab,r}|\le H/(4A^2)+1$. The intervals
$0\le h<H$ and $0\le h+L_{ab,r}<H$ have exactly $H-|L_{ab,r}|$
integers in common. The conditions $(t,W)=1$ and $(s,W)=1$
exclude at most $\Delta$ choices each, since $h'$ is a translate
of $h$. Thus the number of edges for these $M,r,a,b$ lies between
\[
 H-H/(4A^2)-1-2\Delta\qquad\text{and}\qquad H.
\]
The lower bound is at least $0.9H$ for all sufficiently large $A$.
Summing over the $Bm^2k$ choices of $M,r,a,b$ gives the bounds for $E$.

Finally fix $M$ and a left vertex $v=(a,t)$. First fix $b\in\cB$.
For an edge from $v$ to $(b,s)$ we must have
$d_r\equiv-bt\pmod a$. This is a nonzero residue class modulo $a$.
By the Chinese remainder theorem it lifts to $\varphi(W/a)$ reduced
residue classes modulo $W$. By \eqref{eq:uniform-d} the number of
primes $r\in\cS(M)$ satisfying $d_r\equiv-bt\pmod a$ is therefore
\[
 \varphi(W/a)\frac{k}{\varphi(W)}=\frac{k}{a-1}.
\]
For each such $r$ the only possible right vertex is $(b,s)$ with
$s=(bt+d_r)/a$. This gives an edge only if $(b,s)\in\cV_b$.
Summing over $b\in\cB$, we obtain
\[
 \deg_M(v)
 =\sum_{b\in\cB}\#\{(r,s):(M,r,v,(b,s))\in\cE\}
 \le\sum_{b\in\cB}\frac{k}{a-1}
 =\frac{mk}{a-1}\le\frac{mk}{A-1}.
\]
For a right vertex $w=(b,s)$, fixing $a\in\cA$ gives
$d_r\equiv as\pmod b$ and $t=(as-d_r)/b$. Summing over $a$ gives
$\deg_M(w)\le mk/(b-1)\le mk/(A-1)$.
\end{proof}

Put $L_D=\lceil\log_2 D\rceil$. For each $A$ we take the least
integer $R$ for which
\begin{equation}\label{eq:Rchoice}
 R\ge2^{A^4},\qquad B\ge D L_D^4.
\end{equation}
To see that such an $R$ exists, fix $A$ and let $R$ tend to infinity.
Then $W$ and $k$ are fixed. Write
$\pi_u(R)=\#\{r\in\cR:r\equiv u\pmod W\}$. By the prime number
theorem in arithmetic progressions and a count in full periods modulo $W$,
\[
 \pi_u(R)\sim\frac{0.04R}{\varphi(W)\log R},\qquad
 \#\{1\le l\le R/4:(l,W)=1\}=\frac{R\varphi(W)}{4W}+O_W(1).
\]
For each $u$ we choose an unordered subset of $A^{10}$ primes from
the corresponding class. The classes are disjoint, so we recover each
subset from $\cS$ by selecting the primes congruent to $u$ modulo $W$.
Since $M$ determines $l$ and $\cS(M)$, each $M$ is counted once.
Hence
\[
 B=\#\{1\le l\le R/4:(l,W)=1\}
    \prod_{u\in\mathcal U_W}\binom{\pi_u(R)}{A^{10}}
 \gg_{A,k}\frac{R^{k+1}}{(\log R)^k}.
\]
Here the total number of primes selected is $A^{10}\varphi(W)=k$.
Since $D\le2.08mAH\ll_{A,k}R^k$, we have $L_D\ll_{A,k}\log R$ and
\[
 \frac{B}{DL_D^4}\gg_{A,k}\frac{R}{(\log R)^{k+4}}\longrightarrow\infty.
\]

\subsection{Prime configurations and the weights}
Write $x=\lfloor X\rfloor$ and $Y=(x/R)^{1/2}$. Suppose that
\begin{equation}\label{eq:scale}
 Y>\max(D^3,2H,2R),\qquad 3A^2H<D^3.
\end{equation}
Let $\Omega$ be the set of integer pairs $(U,V)$ satisfying
\begin{equation}\label{eq:Omega}
 \begin{gathered}
 Y/A<U\le1.02Y/A,\qquad Y/(200AH)<V\le Y/(100AH),\\
 U\equiv0\pmod W,\quad V\equiv1\pmod W,\quad
 (U,J)=1,\quad V\equiv0\pmod J,\\
 P_v(U,V)=cU+tV\text{ is prime for every }v=(c,t)\in\cV.
 \end{gathered}
\end{equation}
We call each pair $(U,V)\in\Omega$ a \emph{prime configuration}. Put
\[
 N=|\Omega|,\qquad
 N_u=\#\{(U,V)\in\Omega:U\equiv u\pmod J\}
 \quad(u\in\mathcal U_J).
\]
For a fixed configuration write $P_v=P_v(U,V)$. Since $A\le c\le1.04A$
and $0<t<cH$, we have
\[
 Y<cU<P_v\le c\left(\frac{1.02Y}{A}+\frac{H Y}{100AH}\right)
 \le1.04(1.02+0.01)Y<1.08Y.
\]

We claim that distinct vertices give distinct primes. Suppose to the
contrary that $v=(c,t)\ne w=(b,s)$ and $P_v=P_w=P$. Then
\[
 (c-b)P=cP_w-bP_v=(cs-bt)V.
\]
Since $0<V\le Y/(100AH)<Y<P$ and $P$ is prime, it follows that
$P\mid cs-bt$. But \eqref{eq:dets} and \eqref{eq:scale} give
$0<|cs-bt|<3A^2H<D^3<Y<P$, a contradiction.

For an edge $(M,r,v,w)$ with $v=(a,t)$ and $w=(b,s)$ we have
$a<b$ by the choice of $\cA,\cB$. Since
$aP_w-bP_v=d_rV>0$, we obtain
\[
 r\le1.04R<Y<P_v<P_w<1.08Y.
\]
In particular the three primes are distinct. Also
\[
 x=RY^2<rP_vP_w\le1.04(1.08)^2RY^2<2x.
\]
The product is an integer, so it is at least $x+1>X$ and at most $2X$.
Thus every configuration and every edge give an element of $\cT(X)$.

We give equal weight to the $NE$ pairs consisting of a prime
configuration and an edge. The weight of $n$ is proportional to the
number of these pairs for which $rP_vP_w=n$. For $NE>0$ define
\begin{equation}\label{eq:weight}
 w_X(n)=\frac{X}{\log X}\frac1{NE}
 \sum_{(U,V)\in\Omega}\ \sum_{(M,r,v,w)\in\cE}
      \one_{\{n=rP_vP_w\}}.
\end{equation}
We choose $A=A(X)$ in Section~\ref{sec:parameters}. Write $\EE_\Omega$ for
the uniform average over $\Omega$. For each fixed edge this gives
\[
 \EE_\Omega F(rP_vP_w)=\frac1N\sum_{(U,V)\in\Omega}F(rP_vP_w).
\]
Each configuration and edge give just one $n$. Thus for any function $F$,
\begin{equation}\label{eq:mean}
 \frac{\log X}{X}\sum_n w_X(n)F(n)
 =\frac1E\sum_{(M,r,v,w)\in\cE}\EE_\Omega F(rP_vP_w).
\end{equation}
Taking $F=1$ gives $W_X=X/\log X$.

\subsection{Factorization at the three primes}
For $z\in\F_p^\times$ the substitution $x=zy$ in
$S(z^{-1},z^{-1};p)$ gives
\[
 Z_p(z)=J_p(z^{-2})=Z_p(-z),\qquad |Z_p(z)|\le2,
\]
where the inequality is Weil's bound \cite{Weil}. For squarefree $n$,
put $n_p=n/p$ for each $p\mid n$ and let $\overline{n_p}$ denote its
inverse modulo $p$. Since $\sum_{p\mid n}n_p\overline{n_p}\equiv1\pmod n$,
we have
\[
 \e_n(y)=\prod_{p\mid n}\e_p(\overline{n_p}y).
\]
The Chinese remainder theorem identifies the units modulo $n$ with
the tuples of units modulo the primes dividing $n$. Applying the last
identity to $y=x+\bar x$ and summing gives
\[
 K(n)=\prod_{p\mid n} Z_p(n_p).
\]

For an edge $(M,r,v,w)$ write $P=P_v=aU+tV$ and $Q=P_w=bU+sV$.
Multiplying $aQ-bP=d_rV$ by $r$ gives $arQ-brP=MV$. Reducing modulo
$P$ and $Q$, respectively, we get
\[
 rQ\equiv MV/a\pmod P,\qquad rP\equiv-MV/b\pmod Q.
\]
Also $r\mid J$ and $J\mid V$, so $PQ\equiv abU^2\pmod r$.
Using $Z_Q(-z)=Z_Q(z)$, we conclude that
\begin{equation}\label{eq:crt}
 K(rPQ)=Z_r(abU^2)\,Z_P(MV/a)\,Z_Q(MV/b).
\end{equation}
Thus, for fixed $M,U,V$, all edges incident to a given left vertex
have the same factor modulo $P$, and all edges incident to a given
right vertex have the same factor modulo $Q$.

\section{Counting prime configurations and choosing the parameters}\label{sec:parameters}

The factor modulo $r$ in \eqref{eq:crt} depends only on $U\bmod r$.
To compare averages over $\Omega$ with averages over $\mathcal U_J$,
we first count the configurations with $U\equiv u\pmod J$ for fixed
$A$. We then let $A$ grow with $X$.

\subsection{The count for fixed \texorpdfstring{$A$}{A}}
Let $\Lambda$ denote the von Mangoldt function. We use the following
case of the theorem of Tao and Teräväinen on linear forms in primes.

\begin{theorem}[Tao--Teräväinen {\cite[Theorem~1.6]{TT}}]\label{thm:tt}
Fix integers $d\ge2$ and $C_0\ge1$. Let
$\psi_j(\mathbf y)=\mathbf a_j\cdot\mathbf y+b_j$ for $1\le j\le d$,
where $\mathbf a_j\in\mathbb Z^2$ and $b_j\in\mathbb Z$.
Suppose that any two of the vectors $\mathbf a_j$ are linearly
independent and that $|\mathbf a_j|\le C_0$, $|b_j|\le C_0 Z$.
Let $\mathscr D\subseteq[-Z,Z]^2$ be a convex body on which all the
$\psi_j$ are positive. As the integer $Z$ tends to infinity, we have
\[
 \sum_{\mathbf y\in\mathscr D\cap\mathbb Z^2}
       \prod_{j=1}^d\Lambda(\psi_j(\mathbf y))
 =\vol(\mathscr D)\prod_\ell\beta_\ell
   +O_{d,C_0}\bigl(Z^2(\log\log Z)^{-\gamma}\bigr),
\]
where $\gamma=\gamma(d,C_0)>0$, the product runs over primes and
\[
 \beta_\ell=(1-1/\ell)^{-d}\ell^{-2}
 \#\{\mathbf y\in\F_\ell^2:\psi_j(\mathbf y)\ne0
                              \text{ for }1\le j\le d\}.
\]
\end{theorem}

\begin{proposition}\label{prop:N}
Fix a sufficiently large integer $A$ and choose $R$ as in
\eqref{eq:Rchoice}. There is a constant $C_*>0$, independent of
$u\in\mathcal U_J$, such that, as $X\to\infty$,
\begin{equation}\label{eq:Nas}
 N_u\sim C_*\frac{Y^2}{(\log Y)^D},\qquad
 C_*\ge\exp(-C D\log D),
\end{equation}
where $C$ is an absolute constant.
\end{proposition}

\begin{proof}
Fix $u\in\mathcal U_J$. We wish to count the pairs $(U,V)$ in
\eqref{eq:Omega} with $U\equiv u\pmod J$ for which all $D$ values
$P_v(U,V)$ are prime. We first incorporate the congruences into the
linear forms. Since $(W,J)=1$, there are unique $0\le U_0,V_0<WJ$
such that
\[
 (U_0,V_0)\equiv(0,1)\pmod W,\qquad
 (U_0,V_0)\equiv(u,0)\pmod J.
\]
The pairs satisfying the congruences are precisely
\[
 U=U_0+WJy_1,\qquad V=V_0+WJy_2,\qquad
 \mathbf y=(y_1,y_2)\in\mathbb Z^2.
\]
For each $v=(c,t)\in\cV$ put
\[
 \psi_v(\mathbf y)=P_v(U_0+WJy_1,V_0+WJy_2)
                 =WJ(cy_1+ty_2)+cU_0+tV_0.
\]
The two intervals in \eqref{eq:Omega} give a half-open rectangle
$\mathscr D$ in the $\mathbf y$-plane. Its lattice points at which all
the $\psi_v$ are prime are in one-to-one correspondence with the pairs
counted by $N_u$. The translation depends on $u$, but the side lengths
do not. In particular,
\[
 \vol(\mathscr D)=\frac{0.02Y}{AWJ}\frac{Y}{200AHWJ}
               =\frac{10^{-4}Y^2}{A^2H(WJ)^2}.
\]

We apply Theorem~\ref{thm:tt} with $d=D$, $Z=\lceil2Y\rceil$ and
$C_0=10AHWJ$. Both $D$ and $C_0$ are fixed since $A$ is fixed.
The coefficient vectors are $WJ(c,t)$, so any two are linearly
independent by \eqref{eq:dets}. The bounds on the coefficients and
the constant terms follow from $c\le1.04A$, $t<cH$ and
$0\le U_0,V_0<WJ$. For all sufficiently large $X$ the closure of
$\mathscr D$ lies in $[-Z,Z]^2$, and $Y\le\psi_v\le1.08Y$ there.
Closing the rectangle adds $O_A(Y)$ lattice points, each of weight
at most $(\log(1.08Y))^D$. The resulting error is
$O_A(Y(\log Y)^D)=o_A(Y^2)$.

We next show that each local factor is positive and independent of $u$.
If $\ell\mid W$, then $\psi_v(\mathbf y)\equiv t\pmod\ell$ for every
$\mathbf y$, and $(t,W)=1$. If $\ell\mid J$, then
$\psi_v(\mathbf y)\equiv cu\pmod\ell$. This is nonzero since
$c\mid W$, $(W,J)=1$ and $u\in\mathcal U_J$. In both cases all
$\ell^2$ pairs are counted, so
\[
 \beta_\ell=(1-1/\ell)^{-D}\qquad(\ell\mid WJ).
\]

Suppose now that $\ell\nmid WJ$. The change of variables
$\mathbf y\mapsto(U_0+WJy_1,V_0+WJy_2)$ is a bijection of $\F_\ell^2$.
Hence the number of pairs in the definition of $\beta_\ell$ is
\[
 \#\{(U,V)\in\F_\ell^2:cU+tV\ne0
                     \text{ for all }(c,t)\in\cV\}.
\]
This count is independent of the translation $(U_0,V_0)$ and hence
of $u$. To see that it is positive, take $(U,V)=(1,0)$ in $\F_\ell^2$.
This choice removes $t$ from every form and leaves $c$, which is nonzero
modulo $\ell$ since $c\mid W$. In this local count, $(1,0)$ specifies
only the congruences $U\equiv1$ and $V\equiv0\pmod\ell$. The intervals
in \eqref{eq:Omega} do not enter the definition of $\beta_\ell$.
Thus $\beta_\ell\ge\ell^{-2}$ for every prime $\ell$.

For convergence of the product we may omit the finitely many primes
dividing $WJ$ or one of the nonzero determinants in \eqref{eq:dets}.
For every remaining prime the $D$ lines $cU+tV=0$ in $\F_\ell^2$
are distinct and meet only at the origin. Each contributes $\ell-1$
nonzero points, so their union has $1+D(\ell-1)$ points. Thus
\[
 \beta_\ell
 =(1-1/\ell)^{-D}\left(1-\frac D\ell+\frac{D-1}{\ell^2}\right)
 =1+O_D(\ell^{-2}).
\]
This proves absolute convergence.

For a lower bound with an absolute constant we must also account for
the primes omitted above. If $\ell\mid WJ$, none of the forms $\psi_v$
vanishes modulo $\ell$. If $\ell\nmid WJ$, the equation
$\psi_v(y_1,y_2)=0$ defines an affine line in $\F_\ell^2$. Indeed,
$cWJ\ne0$ in $\F_\ell$, so each $y_2$ determines a unique $y_1$.
Each line therefore contains exactly $\ell$ points. Even if some of
the lines coincide, the $D$ forms exclude at most $D\ell$ pairs.
For $\ell>2D$ this gives
\[
 \log\beta_\ell\ge\log(1-D/\ell)-D\log(1-1/\ell)
                 \ge-\frac{2D^2}{\ell^2}.
\]
Indeed, $\log(1-y)\ge-y-2y^2$ for $0\le y\le1/2$ and
$-\log(1-1/\ell)\ge1/\ell$. Using $\beta_\ell\ge\ell^{-2}$ for the
smaller primes, we obtain
\[
 \log\prod_\ell\beta_\ell
 \ge-2\sum_{\ell\le2D}\log\ell-2D^2\sum_{n>2D}n^{-2}
 \ge-CD\log D.
\]
Here the second sum is over all integers $n>2D$. By \eqref{eq:aprimes},
$\log(WJ)\ll A+R\log(2R)\ll D$, since $k\ge2$ and
$D\ge AH=A(2R)^k$. Combining this with the area of $\mathscr D$ gives
\begin{equation}\label{eq:cstar}
 C_*=\frac{10^{-4}}{A^2H(WJ)^2}\prod_\ell\beta_\ell
       \ge\exp(-C D\log D).
\end{equation}

It remains to pass from the von Mangoldt weights to the count $N_u$.
By Theorem~\ref{thm:tt} and the boundary estimate,
\[
 \sum_{\mathbf y\in\mathscr D\cap\mathbb Z^2}
       \prod_{v\in\cV}\Lambda(\psi_v(\mathbf y))
 =C_*Y^2+o_A(Y^2).
\]
The von Mangoldt function also counts proper prime powers. The number
of possible values $p^j\le1.08Y$ with $j\ge2$ is at most
\[
 \sum_{2\le j\le\log_2(1.08Y)}(1.08Y)^{1/j}\ll\sqrt Y\log Y.
\]
Fix $v=(c,t)$ and such a value $p^j$. There are $O(Y)$ choices of $V$,
and each determines at most one $U$ through $cU+tV=p^j$. Summing over
$v$ and $p^j$ and using the bound for the weight of a point, we find
that all these terms contribute
\[
 \ll_A D Y^{3/2}(\log Y)^{D+1}=o_A(Y^2).
\]
The remaining nonzero terms correspond exactly to the $N_u$ pairs
counted above. Since $Y<P_v\le1.08Y$ for every $v$, each such term is
\[
 \prod_{v\in\cV}\log P_v=(\log Y)^D\bigl(1+O_A(1/\log Y)\bigr).
\]
It follows that
\[
 N_u(\log Y)^D\bigl(1+O_A(1/\log Y)\bigr)=C_*Y^2+o_A(Y^2).
\]
Together with \eqref{eq:cstar} this proves \eqref{eq:Nas}.
\end{proof}

\subsection{Choice of the parameters}
Proposition~\ref{prop:N} gives an asymptotic formula for each fixed
$A$. To let $A$ tend to infinity with $X$, we use only the following
finite tests on the counts and the parameters.

For $x=\lfloor X\rfloor\ge3$ put $L_x=\lceil\log_2 x\rceil$.
For each integer $100\le A\le L_x$ with $m\ge1$, choose $R$ by
\eqref{eq:Rchoice}. We require \eqref{eq:count}, \eqref{eq:scale} and
\begin{equation}\label{eq:tests}
 \begin{gathered}
 L_x\ge(B+D+R)^{10},\qquad
 N\ge D^{-D L_D}\frac{Y^2}{L_x^D},\\
 \min_{u\in\mathcal U_J}N_u>0,\qquad
 \max_{u\in\mathcal U_J}N_u\le2\min_{u\in\mathcal U_J}N_u.
 \end{gathered}
\end{equation}
Take $A=A(X)$ to be the largest of these integers satisfying all the
conditions, and define $w_X$ by \eqref{eq:weight}. If there is no such
integer, set $w_X=0$. The interval conditions can be checked by
squaring positive quantities, and $L_D,L_x$ by comparison with powers
of $2$. None of the tests uses the values of $K(n)$.

To prove that $A(X)\to\infty$, fix any sufficiently large integer $A_0$.
With $A=A_0$, the quantities $R,B,D,H,J$ are fixed.
Lemma~\ref{lem:count} gives \eqref{eq:count} and
$D^3\ge(AH)^3>3A^2H$. Thus \eqref{eq:scale} and the first inequality
in \eqref{eq:tests} hold for all sufficiently large $X$.
Since the constant $C_*$ in Proposition~\ref{prop:N} is the same for
all $u$ and $\mathcal U_J$ is finite, we have simultaneously
\[
 \frac34C_*\frac{Y^2}{(\log Y)^D}
 \le N_u\le
 \frac54C_*\frac{Y^2}{(\log Y)^D}
 \qquad(u\in\mathcal U_J)
\]
for all sufficiently large $X$. In particular, every $N_u$ is positive
and the ratio of the largest to the smallest is at most $5/3$.
By \eqref{eq:cstar}, for $A_0$ sufficiently large we have
\[
 D^{-D L_D}=\exp(-L_D D\log D)\le C_*/2,
\]
since $L_D\to\infty$ as $A_0\to\infty$ and $C$ in \eqref{eq:cstar}
is absolute. Using $\log Y\le L_x$ we deduce that
\[
 N=\sum_{u\in\mathcal U_J}N_u
 \ge\min_{u\in\mathcal U_J}N_u
 \ge D^{-D L_D}\frac{Y^2}{L_x^D}.
\]
Thus $A_0$ passes all the tests once $X$ is sufficiently large in
terms of $A_0$. It follows that $A(X)\ge A_0$ for all such $X$.
Thus $A(X)\to\infty$. We have used Proposition~\ref{prop:N} only
with $A$ fixed.

For this choice of $A(X)$, \eqref{eq:Rchoice} and \eqref{eq:tests}
give
\begin{equation}\label{eq:growth}
 R\to\infty,\qquad B+D+R\le L_x^{1/10},\qquad
 \log Y=\tfrac12(\log x-\log R)\sim\tfrac12\log X\asymp L_x.
\end{equation}
Indeed, $\log R\le(\log L_x)/10=o(\log X)$.

Write $\EE_u$ for the uniform average over $\mathcal U_J$. The mean
$N/\varphi(J)$ of the counts $N_u$ lies between their minimum and
maximum. By \eqref{eq:tests} we therefore have
\[
 \frac1{2\varphi(J)}\le\frac{N_u}{N}\le\frac2{\varphi(J)}
 \qquad(u\in\mathcal U_J).
\]
Grouping the configurations according to $U\bmod J$, we obtain, for
every nonnegative function $F$ on $\mathcal U_J$,
\begin{equation}\label{eq:transfer}
 \tfrac12\EE_u F(u)
 \le\EE_\Omega F(U\bmod J)
 =\sum_{u\in\mathcal U_J}\frac{N_u}{N}F(u)
 \le2\EE_u F(u).
\end{equation}
Under the uniform measure on $\mathcal U_J$, the Chinese remainder
theorem identifies $u$ with a uniform element of
$\prod_{r\in\cR}\F_r^\times$. Thus the residues $u\bmod r$ are
independent, each uniformly distributed on $\F_r^\times$.

\section{Moment estimates over finite fields}\label{sec:ff}

Using $Z_p(z)=J_p(z^{-2})$, we can write the first two factors
in \eqref{eq:crt} as
\[
 Z_r(abU^2)=J_r\bigl((ab)^{-2}U^{-4}\bigr),\qquad
 Z_P(MV/a)=J_P\bigl((a/M)^2V^{-2}\bigr).
\]
We shall estimate joint moments of $J_p(c_i u^{-b_0})$ for $b_0=4$
and $b_0=2$. Both the number of factors and the orders of the moments
will vary in the applications.

\subsection{Complete sums of products of symmetric powers}
Let $\nu$ be the semicircle measure on $[-2,2]$ and put
\[
 d\nu(t)=\frac{\sqrt{4-t^2}}{2\pi}\,dt,\qquad
 \chi_j(t)=U_j(t/2)\quad(j\ge0),
\]
where $U_j$ is the Chebyshev polynomial of the second kind of degree $j$.
For $0<\theta<\pi$ we have
\[
 \chi_j(2\cos\theta)=\frac{\sin((j+1)\theta)}{\sin\theta},\qquad
 \chi_j(2)=j+1,\qquad \chi_j(-t)=(-1)^j\chi_j(t).
\]
Substituting $t=2\cos\theta$ gives
\begin{equation}\label{eq:orth}
 \int\chi_i(t)\chi_j(t)\,d\nu(t)
 =\frac2\pi\int_0^\pi\sin((i+1)\theta)\sin((j+1)\theta)\,d\theta
 =\one_{\{i=j\}}.
\end{equation}
In particular, since $\chi_0(t)=1$ and $\chi_1(t)=t$, we have
$\int t\,d\nu(t)=0$ and $\int t^2\,d\nu(t)=1$.

\begin{lemma}\label{lem:joint}
Let $p$ be an odd prime, let $c_1,\ldots,c_s$ be distinct elements of
$\F_p^\times$ and let $b_0\in\{2,4\}$. For nonnegative integers
$j_1,\ldots,j_s$ with $\sum_i j_i>0$ and any $\xi\in\F_p$, we have
\begin{equation}\label{eq:joint}
 \left|\sum_{u\in\F_p^\times}\e_p(\xi u)
    \prod_{i=1}^s\chi_{j_i}\bigl(J_p(c_i u^{-b_0})\bigr)\right|
 \le 5\sqrt p\prod_{i=1}^s(j_i+1).
\end{equation}
\end{lemma}

For the case $s=1$, $c_1=1$ and $b_0=2$, see~\cite[Lemma~2.1]{LZThree}. We shall need
an estimate uniform in both the number of factors
and the degrees of the symmetric powers.

\begin{proof}
Let $\mathcal K$ be the normalized rank-two Kloosterman sheaf on
$\mathbb G_m$ over $\F_p$. It is lisse and pure of weight zero, with
trace $-J_p$ and trivial determinant. It is tame at zero and has Swan
conductor one at infinity \cite[Theorem~4.1.1 and \S11.0.2]{Katz}.

Put $m_i(z)=c_i z$, $\rho(u)=u^{-b_0}$ and
$\mathcal K_i=\rho^*m_i^*\mathcal K$. Since the $c_i$ are distinct,
the geometric monodromy group of $\bigoplus_i m_i^*\mathcal K$ is
$\SL_2^s$ by Fouvry, Kowalski and Michel
\cite[Example~2.3(1) and Lemma~2.4]{FKM}.
Since $p\nmid b_0$, pullback by the finite étale map $\rho$ restricts
the geometric representation to a subgroup of finite index. Thus
$\bigoplus_i\mathcal K_i$ has the same geometric monodromy group
by the connectedness of $\SL_2^s$.

Let $\mathcal L_\xi$ be the Artin--Schreier sheaf with trace
$\e_p(\xi u)$, trivial if $\xi=0$. Put
\[
 \mathcal F=\mathcal L_\xi\otimes\bigotimes_{i=1}^s\Sym^{j_i}\mathcal K_i,
 \qquad r_0=\operatorname{rank}\mathcal F=\prod_{i=1}^s(j_i+1)>1.
\]
The external tensor product of the symmetric powers is irreducible
for $\SL_2^s$, and the rank-one twist preserves irreducibility.
Thus $\mathcal F$ is lisse, geometrically irreducible and pure of
weight zero. Since $\Tr(\Sym^j g)=\chi_j(\Tr g)$ for $g\in\SL_2$,
its trace is the summand in \eqref{eq:joint} times $(-1)^{\sum_i j_i}$.

At infinity the largest slope of $\mathcal K$ is at most its Swan
conductor, which is one. By tame pullback \cite[\S1.13.1]{Katz},
each $\mathcal K_i$ has slopes at most $b_0$ at zero and is tame at
infinity. By Katz~\cite[Lemma~1.3]{Katz}, the largest slope
of a tensor product is at most the largest slope
of its factors. The same bound holds for symmetric
powers, since they are direct summands of tensor
powers in characteristic zero. The twist $\mathcal L_\xi$ is
unramified at zero and has slope at most one at infinity
\cite[proof of Proposition~2.8]{Michel}. Thus Deligne's bound
\cite[Corollary~(3.3.4)]{Deligne}, in the form given by Michel
\cite[Lemmas~2.0--2.1]{Michel} for $\mathbb G_m$, gives
\[
 \left|\sum_{u\in\F_p^\times}\Tr(\Frob_u\mid\mathcal F)\right|
 \le \bigl(\Swan_0(\mathcal F)+\Swan_\infty(\mathcal F)\bigr)\sqrt p
 \le (b_0+1)r_0\sqrt p\le 5r_0\sqrt p.\qedhere
\]
\end{proof}

\subsection{Joint moments and sums over arithmetic progressions}
Let $p,c_1,\ldots,c_s$ and $b_0$ be as in Lemma~\ref{lem:joint} and put
\[
 T_i(u)=J_p(c_i u^{-b_0})\qquad(1\le i\le s,\ u\in\F_p^\times).
\]
We first compare the joint moments of the $T_i$ with those of
independent random variables $X_1,\ldots,X_s$, each with distribution
$\nu$.

\begin{lemma}\label{lem:moment}
Let $a_1,\ldots,a_s$ be nonnegative integers and put $a=\sum_i a_i$.
Then
\begin{equation}\label{eq:moment}
 \left|\frac1{p-1}\sum_{u\in\F_p^\times}\prod_{i=1}^s T_i(u)^{a_i}
          -\EE\prod_{i=1}^s X_i^{a_i}\right|
 \le\frac{10\cdot2^a}{\sqrt p}.
\end{equation}
\end{lemma}

\begin{proof}
With $\chi_{-1}=0$ we have $t\chi_j(t)=\chi_{j+1}(t)+\chi_{j-1}(t)$
for $j\ge0$. By induction, for every integer $v\ge0$ we can write
\[
 t^v=\sum_{j=0}^v b_{v,j}\chi_j(t),\qquad b_{v,j}\ge0.
\]
Evaluating at $t=2$ and integrating against $\nu$, respectively, we
obtain
\[
 \sum_{j=0}^v b_{v,j}(j+1)=2^v,\qquad
 b_{v,0}=\int t^v\,d\nu(t),
\]
where the second identity follows from \eqref{eq:orth}.
On expanding $\prod_i T_i(u)^{a_i}$, the term with
$j_1=\cdots=j_s=0$ is
\[
 \prod_{i=1}^s b_{a_i,0}
 =\prod_{i=1}^s\EE X_i^{a_i}
 =\EE\prod_{i=1}^s X_i^{a_i}
\]
by independence. Applying Lemma~\ref{lem:joint} with $\xi=0$ to the
remaining terms, we bound their total contribution to the average by
\[
 \frac{5\sqrt p}{p-1}\prod_{i=1}^s
    \left(\sum_{j=0}^{a_i}b_{a_i,j}(j+1)\right)
 =\frac{5\sqrt p}{p-1}\,2^a
 \le\frac{10\cdot2^a}{\sqrt p}.\qedhere
\]
\end{proof}

We next use the additive twists in \eqref{eq:joint} to restrict the
sum over $u$ to an arithmetic progression.

\begin{lemma}\label{lem:ap}
Let $F$ be a fixed real polynomial and let
$I=\{v+dh:1\le h\le L\}\subseteq\F_p^\times$, where
$v\in\F_p$, $d\in\F_p^\times$ and $L$ is an integer with $1\le L\le p$. Then
\begin{equation}\label{eq:ap}
 \sum_{u\in I}\prod_{i=1}^s F(T_i(u))
 =L\left(\int F\,d\nu\right)^s
  +O\bigl(C_F^s\sqrt p\log(2p)\bigr),
\end{equation}
where $C_F\ge1$ depends only on $F$ and the implied constant is absolute.
\end{lemma}

\begin{proof}
Write $F=\sum_{j=0}^{d_F} f_j\chi_j$. By \eqref{eq:orth},
$f_0=\int F\,d\nu$. On expanding the product, the term with all
indices zero contributes $Lf_0^s$. For the other terms we use
Fourier inversion on $\F_p$. Write
\[
 \widehat{\one_I}(\xi)=\sum_{u\in I}\e_p(-\xi u),\qquad
 \one_I(u)=\frac1p\sum_{\xi\in\F_p}\widehat{\one_I}(\xi)\e_p(\xi u).
\]
For $\xi\ne0$, choose $b\equiv\xi d\pmod p$ with
$1\le |b|\le(p-1)/2$. Summing a geometric progression gives
\[
 |\widehat{\one_I}(\xi)|
 \le\min\left(L,\frac1{|\sin(\pi b/p)|}\right)
 \le\min\left(L,\frac p{2|b|}\right).
\]
Since multiplication by $d$ permutes $\F_p^\times$ and
$\widehat{\one_I}(0)=L$, we obtain
\[
 \sum_{\xi\in\F_p}|\widehat{\one_I}(\xi)|
 \le L+p\sum_{1\le b\le(p-1)/2}\frac1b\ll p\log(2p).
\]
For $\sum_i j_i>0$, Fourier inversion and Lemma~\ref{lem:joint}
therefore give
\[
 \left|\sum_{u\in I}\prod_{i=1}^s\chi_{j_i}(T_i(u))\right|
 \le\frac{5\sqrt p}{p}\prod_{i=1}^s(j_i+1)
       \sum_{\xi\in\F_p}|\widehat{\one_I}(\xi)|
 \ll\sqrt p\log(2p)\prod_{i=1}^s(j_i+1).
\]
Multiplying by $\prod_i|f_{j_i}|$ and summing over these indices
gives \eqref{eq:ap} with $C_F=1+\sum_{j=0}^{d_F}|f_j|(j+1)$.
\end{proof}

\section{The weighted first moment}\label{sec:signed}

\subsection{A bilinear sum over the edges}\label{sec:bilinear}
We wish to estimate $T_X/W_X$. By \eqref{eq:mean} this equal to
averaging $K(rP_vP_w)$ over the configurations and the edges. For an
edge $(M,r,v,w)$ with $v=(a,t)$ and $w=(b,s)$, \eqref{eq:crt} gives
\[
 K(rP_vP_w)=Z_r(abU^2)\,Z_{P_v}(MV/a)\,Z_{P_w}(MV/b).
\]
Fix $M$ and $(U,V)$. The second factor is the same for all edges
incident to $v$, and the third is the same for all edges incident to
$w$. We shall use this fact to obtain cancellation in the sum over
the edges without making any assumption on the distribution of the
two factors.

Let $G$ be a fixed real odd polynomial. For each $M\in\cM$ and
$(U,V)\in\Omega$, assign complex numbers $\alpha_v$ and $\beta_w$
to the left and right vertices, respectively, with
$|\alpha_v|,|\beta_w|\le1$. These numbers may depend on $M,U,V$,
but we use the same value at a vertex on every edge incident to it.
Put
\[
 \mathcal B_G(M;U,V)
 =\sum_{(r,v,w):\,(M,r,v,w)\in\cE}
    G\bigl(Z_r(abU^2)\bigr)\alpha_v\overline{\beta_w}.
\]
For the first moment we take
\[
 G(t)=t,\qquad
 \alpha_v=\tfrac12 Z_{P_v}(MV/a),\qquad
 \beta_w=\tfrac12 Z_{P_w}(MV/b).
\]
These values are real, and Weil's bound gives $|\alpha_v|,|\beta_w|\le1$.
Each summand is then $K(rP_vP_w)/4$, so by \eqref{eq:mean},
\[
 \frac{T_X}{W_X}=\frac4E\sum_{M\in\cM}\EE_\Omega\mathcal B_G(M;U,V).
\]
We allow general odd polynomials because we shall also approximate
the sign function when proving \eqref{eq:signmass}.

\begin{proposition}\label{prop:bilinear}
Uniformly in the choice of the vertex values, we have
\begin{equation}\label{eq:bilinear}
 \frac1E\sum_{M\in\cM}\EE_\Omega|\mathcal B_G(M;U,V)|
 \ll_G\frac{\sqrt{\log W}}m\ll_G\frac{\log A}{\sqrt A}.
\end{equation}
\end{proposition}

In \eqref{eq:bilinear} we take the absolute value only after summing
over all edges for the given $M$. We then average over $\Omega$ and
sum over $M$.

To prove Proposition~\ref{prop:bilinear}, we shall first establish
an auxiliary estimate for bilinear sums involving Kloosterman sums
modulo $r$. In Section~\ref{sec:shifts} we shall deduce
\eqref{eq:bilinear} from this estimate by Fourier inversion.

Fix $M\in\cM$. Write $\sum_{a,b}$ for the sum over $a\in\cA$,
$b\in\cB$, and $\sum_r$ for the sum over $r\in\cS(M)$. Put
\[
 \mathcal I_{\cA}=\{(a,i):a\in\cA,\ 1\le i<a\},\qquad
 \mathcal I_{\cB}=\{(b,j):b\in\cB,\ 1\le j<b\}.
\]
For each $a,b,r$, let $i=i(a,b,r)$ and $j=j(a,b,r)$ be the
residues determined by \eqref{eq:res}. For $u\in\mathcal U_J$ put
\[
 C_{r,ab}(u)=Z_r(ab u^2)=J_r\bigl((ab)^{-2}u^{-4}\bigr).
\]
For $f\in\mathbb C^{\mathcal I_{\cA}}$ and
$g\in\mathbb C^{\mathcal I_{\cB}}$ define
\begin{align}
 L_r(u;f,g)
 &=\sup_{0\le z\le W}
   \left|\sum_{a,b}G(C_{r,ab}(u))f_{a,i}\overline{g_{b,j}}\,
          \e\left(\frac z{ab}\right)\right|,\label{eq:Lr}\\
 \mathcal L_M(u)
 &=\sup_{\|f\|_2=\|g\|_2=1}\frac1k\sum_r L_r(u;f,g).
 \label{eq:LM}
\end{align}
Since $ab\mid W$, the sum in \eqref{eq:Lr} is periodic in the real
variable $z$ with period $W$. In \eqref{eq:Lr} we may choose $z$
separately for each $r$. In \eqref{eq:LM} we use the same pair of
vectors $f,g$ for all $r$.

The auxiliary estimate we need is
\begin{equation}\label{eq:Lgoal}
 \EE_u\mathcal L_M(u)\ll_G\frac{\sqrt{\log W}}A,
\end{equation}
uniformly in $M$, where $\EE_u$ denotes the uniform average over
$\mathcal U_J$. We first treat fixed vectors $f,g$ and then turn
to the supremum in \eqref{eq:LM}.

\subsection{High moments for fixed vectors}\label{sec:fixed}
Fix unit vectors $f,g$ independently of $u$ and $r$. Our aim in this
subsection is to prove
\[
 \frac1k\sum_r\EE_u L_r(u;f,g)\ll_G\frac{\sqrt{\log W}}A.
\]
To isolate the dependence on the selected coordinates, put
\[
 i_r=i(a,b,r),\qquad j_r=j(a,b,r),\qquad
 \eta_{ab}=f_{a,i_r}\overline{g_{b,j_r}},\qquad
 v_r^2=\sum_{a,b}|\eta_{ab}|^2,
\]
where $v_r\ge0$ and the dependence of $\eta_{ab}$ on $r$ is understood.
Write $M_G=\max(1,\max_{|t|\le2}|G(t)|)$. Since $|C_{r,ab}(u)|\le2$,
the triangle inequality and Cauchy--Schwarz over the $m^2$ pairs
$(a,b)$ give
\[
 L_r(u;f,g)\le M_G\sum_{a,b}|\eta_{ab}|
 \le M_G\left(\sum_{a,b}1\right)^{1/2}
         \left(\sum_{a,b}|\eta_{ab}|^2\right)^{1/2}
 =M_Gm v_r.
\]
We shall use high moments to replace the factor $m$ by
$O_G(\sqrt{\log W})$ on averaging over $u$. The factor $1/A$ will
come from averaging $v_r$ over $r$.

We first compute the mean square of $v_r$. Put
\[
 F_a=\sum_{i=1}^{a-1}|f_{a,i}|^2,\qquad
 D_b=\sum_{j=1}^{b-1}|g_{b,j}|^2.
\]
Since $\sum_a F_a=\sum_b D_b=1$, we have
$v_r^2\le\sum_{a,b}F_aD_b=1$. To improve on this bound on average,
fix $a,b$. By \eqref{eq:res}, the pair $(i_r,j_r)$ equals $(i,j)$
if and only if
\[
 d_r\equiv-bi\pmod a,\qquad d_r\equiv aj\pmod b.
\]
For $1\le i<a$ and $1\le j<b$ these congruences specify one reduced
residue class modulo $ab$. Write $W=abW_1$. Since $(ab,W_1)=1$,
this class lifts to $\varphi(W_1)$ reduced residue classes modulo $W$.
By \eqref{eq:uniform-d}, each of these classes contains $d_r$ for
exactly $k/\varphi(W)$ choices of $r$. Hence
\[
 \#\{r\in\cS(M):(i_r,j_r)=(i,j)\}
 =\varphi(W_1)\frac{k}{\varphi(W)}
 =\frac{k}{(a-1)(b-1)}.
\]
It follows that
\[
 \frac1k\sum_r |f_{a,i_r}g_{b,j_r}|^2
 =\frac1{(a-1)(b-1)}
   \sum_{i=1}^{a-1}\sum_{j=1}^{b-1}|f_{a,i}|^2|g_{b,j}|^2
 =\frac{F_aD_b}{(a-1)(b-1)}.
\]
We may sum these identities over $a,b$ without any assumption of
independence between the different pairs. This gives
\begin{equation}\label{eq:vr}
 \frac1k\sum_r v_r^2
 =\sum_{a,b}\frac{F_aD_b}{(a-1)(b-1)}
 \le\frac1{(A-1)^2}.
\end{equation}

We now fix $r$ and estimate the sum in \eqref{eq:Lr}, which we denote by
\[
 S(z)=\sum_{a,b}\eta_{ab}\,G(C_{r,ab}(u))\,\e\left(\frac z{ab}\right).
\]
If $v_r=0$, then $S(z)=0$ for all $z$. Suppose that $v_r>0$.
For fixed $z$ write
\[
 S(z)=v_r S_r(z),\qquad
 S_r(z)=\sum_{a,b}\gamma_{ab}G(C_{r,ab}(u)),\qquad
 \gamma_{ab}=\frac{\eta_{ab}}{v_r}\,\e\left(\frac z{ab}\right).
\]
The coefficients are independent of $u$. By the definition of $v_r$
and the Cauchy--Schwarz estimate above,
\[
 \sum_{a,b}|\gamma_{ab}|^2=1,\qquad
 \sum_{a,b}|\gamma_{ab}|=\frac1{v_r}\sum_{a,b}|\eta_{ab}|\le m.
\]

All the $C_{r,ab}(u)$ depend on the same residue $u\bmod r$.
To estimate the moments of $S_r(z)$ we shall use \eqref{eq:moment}
to compare them with the moments of a sum of independent variables.
Under $\EE_u$ the residue $u\bmod r$ is uniform on $\F_r^\times$.
Since $C_{r,ab}(u)=J_r((ab)^{-2}u^{-4})$, we need to check that the
elements $(ab)^{-2}$ of $\F_r^\times$ are distinct. If
$(a,b)\ne(a',b')$, unique factorization and $\cA\cap\cB=\varnothing$
give $ab\ne a'b'$. Moreover,
\[
 ab+a'b'\le 2(1.04A)^2<2^{A^4}\le r.
\]
Thus $ab\not\equiv\pm a'b'\pmod r$, as required.

Let the $X_{ab}$ be independent random variables with distribution
$\nu$ and put
\[
 S_0(z)=\sum_{a,b}\gamma_{ab}G(X_{ab}).
\]
We shall eventually take the maximum over $W$ integer values of $z$.
For this reason we take $q=\lceil\log W\rceil$, so that
$W^{1/(2q)}\le\sqrt e$. Write
\[
 G(t)=\sum_{j=0}^{d_G}\lambda_j t^j,\qquad
 B_G=1+\sum_{j=0}^{d_G}|\lambda_j|2^j.
\]

Expand $|S_r(z)|^{2q}=S_r(z)^q\overline{S_r(z)}^{\,q}$ and do the
same for $S_0(z)$. A term in either expansion is specified by $2q$
choices of a pair $(a_h,b_h)$ and a degree $j_h$. Since $G$ is real,
conjugation affects only the coefficients $\gamma_{ab}$.
For each pair $(a,b)$ collect its occurrences by putting
\[
 n_{ab}=\sum_{\substack{1\le h\le2q\\(a_h,b_h)=(a,b)}}j_h,
 \qquad \sum_{a,b}n_{ab}=\sum_{h=1}^{2q}j_h.
\]
By Lemma~\ref{lem:moment} with $p=r$ and $b_0=4$, we have
\[
 \left|\EE_u\prod_{a,b}C_{r,ab}(u)^{n_{ab}}
       -\EE\prod_{a,b}X_{ab}^{n_{ab}}\right|
 \le\frac{10}{\sqrt r}\prod_{h=1}^{2q}2^{j_h}.
\]
Multiplying by the absolute value of the coefficient gives a factor
$|\gamma_{a_h b_h}|\,|\lambda_{j_h}|2^{j_h}$ for each $h$.
The choices for the $2q$ positions are unrestricted, so summing gives
\begin{equation}\label{eq:compare}
 \begin{aligned}
 \left|\EE_u|S_r(z)|^{2q}-\EE|S_0(z)|^{2q}\right|
 &\le\frac{10}{\sqrt r}
    \left(\sum_{a,b}|\gamma_{ab}|
          \sum_{j=0}^{d_G}|\lambda_j|2^j\right)^{2q}\\
 &\le\frac{10(mB_G)^{2q}}{\sqrt r}.
 \end{aligned}
\end{equation}

It remains to bound the moment of $S_0(z)$. Since $G$ is odd and
$\nu$ is symmetric about zero, $\EE G(X_{ab})=0$. Also
$|G(X_{ab})|\le M_G$. For any real random variable $Z$ with
$\EE Z=0$ and $|Z|\le T$, where $T>0$, convexity gives, for $t\in\mathbb R$,
\begin{equation}\label{eq:mgf}
 \EE e^{tZ}
 \le\EE\left(\frac{T+Z}{2T}e^{tT}+\frac{T-Z}{2T}e^{-tT}\right)
 =\cosh(tT)\le e^{t^2T^2/2}.
\end{equation}
The last inequality follows by comparing the power series using
$(2j)!\ge2^j j!$. By independence and \eqref{eq:mgf},
\begin{align*}
 \EE\exp(t\Re S_0(z))
 &=\prod_{a,b}\EE\exp\bigl(t(\Re\gamma_{ab})G(X_{ab})\bigr)\\
 &\le\exp\left(\frac{t^2M_G^2}{2}\sum_{a,b}(\Re\gamma_{ab})^2\right)
 \le\exp(t^2M_G^2/2),
\end{align*}
since $\sum_{a,b}|\gamma_{ab}|^2=1$. The same bound holds for
$-\Re S_0(z)$ and $\pm\Im S_0(z)$.

If $|S_0(z)|\ge y>0$, at least one of these four real quantities is
at least $y/\sqrt2$. For any one of them, say $Y_0$, Markov's
inequality gives
\[
 \PP(Y_0\ge y/\sqrt2)
 \le \exp\left(-\frac{ty}{\sqrt2}+\frac{t^2M_G^2}{2}\right)
 \qquad(t>0).
\]
Taking $t=y/(\sqrt2 M_G^2)$ and adding the four bounds, we obtain
$\PP(|S_0(z)|\ge y)\le4\exp(-y^2/(4M_G^2))$. Hence
\begin{align*}
 \EE |S_0(z)|^{2q}
 &=2q\int_0^\infty y^{2q-1}\PP(|S_0(z)|\ge y)\,dy\\
 &\le8q\int_0^\infty y^{2q-1}e^{-y^2/(4M_G^2)}\,dy
 =4(4M_G^2)^q q!,
\end{align*}
where we used the substitution $x=y^2/(4M_G^2)$.

We now return to $S_r(z)$. By \eqref{eq:aprimes}, $q\ll A$ and
$m\ll A$. Since $G$ is fixed and $r\ge2^{A^4}$, the error in
\eqref{eq:compare} is at most
\[
 10\exp\bigl(O_G(A\log A)-\tfrac12 A^4\log 2\bigr)=o_G(1).
\]
Using $q!\le q^q$, we conclude that for some constant $C_G$ depending
only on $G$,
\begin{equation}\label{eq:2q}
 \EE_u|S_r(z)|^{2q}\le(C_Gq)^q
\end{equation}
uniformly in $z$.

The value of $z$ attaining the supremum in \eqref{eq:Lr} may depend
on $u$. We first take the maximum over the integers $0,\ldots,W-1$.
We apply Hölder's inequality and bound the maximum of the $2q$-th
powers by their sum. Since $S(z)=v_rS_r(z)$, \eqref{eq:2q} gives
\begin{align*}
 \EE_u\max_{0\le n<W}|S(n)|
 &\le\left(\EE_u\max_{0\le n<W}|S(n)|^{2q}\right)^{1/(2q)}\\
 &\le\left(\sum_{n=0}^{W-1}\EE_u|S(n)|^{2q}\right)^{1/(2q)}
 \le W^{1/(2q)}(C_Gq)^{1/2}v_r.
\end{align*}
This requires no independence between the values $S(n)$.

For real $z$, we use $ab\ge A^2$ and the earlier Cauchy--Schwarz bound to get
\[
 |S'(z)|\le 2\pi M_G\sum_{a,b}\frac{|\eta_{ab}|}{ab}
 \le\frac{2\pi M_Gm}{A^2}v_r.
\]
For $0\le z<W$ the same bound holds for $|S(z)-S(\lfloor z\rfloor)|$,
and $S(W)=S(0)$. Thus
\[
 \EE_u L_r(u;f,g)
 \le\left(W^{1/(2q)}(C_Gq)^{1/2}+\frac{2\pi M_Gm}{A^2}\right)v_r.
\]
Since $W^{1/(2q)}\le\sqrt e$, $q\ll\log W$ and $m\ll A$, this is
$O_G(\sqrt{\log W}\,v_r)$, also when $v_r=0$.

Applying Cauchy--Schwarz in $r$ to $1$ and $v_r$ and using \eqref{eq:vr}, we get
\[
 \frac1k\sum_r v_r
 \le\left(\frac1k\sum_r 1\right)^{1/2}
     \left(\frac1k\sum_r v_r^2\right)^{1/2}
 \le\frac1{A-1}.
\]
Consequently, for every fixed pair of unit vectors,
\begin{equation}\label{eq:fixed}
 \begin{aligned}
 \EE_u L_r(u;f,g)&\ll_G\sqrt{\log W}\,v_r,\\
 \frac1k\sum_r\EE_u L_r(u;f,g)
 &\ll_G\sqrt{\log W}\left(\frac1k\sum_r v_r^2\right)^{1/2}
 \ll_G\frac{\sqrt{\log W}}A.
 \end{aligned}
\end{equation}

To see what remains to be proved, put
$H_u(f,g)=k^{-1}\sum_r L_r(u;f,g)$. We have
\[
 \sup_{\|f\|_2=\|g\|_2=1}\EE_u H_u(f,g)
 \le\EE_u\sup_{\|f\|_2=\|g\|_2=1} H_u(f,g)
 =\EE_u\mathcal L_M(u).
\]
The estimate \eqref{eq:fixed} bounds the left-hand side.
For \eqref{eq:Lgoal} we need an upper bound for the right-hand side,
where the vectors may depend on $u$. In the next subsection we shall
approximate the unit spheres by finite sets and use the independence
of the residues $u\bmod r$ for distinct $r$.

\subsection{A uniform estimate for all unit vectors}\label{sec:uniform}
We first show that, at the cost of a factor of $2$, we may replace
the supremum in \eqref{eq:LM} by a maximum over finitely many pairs
of unit vectors. The same finite sets will serve for every $u$.

Consider the unit sphere in $\mathbb C^d$ with the Euclidean norm.
A $1/4$-net on this sphere is a set of points on the sphere such
that every unit vector lies within distance $1/4$ of one of them.
To construct such a net, start with any point on the sphere. As long
as there is a point at distance greater than $1/4$ from all the
points already chosen, add one such point.

Suppose we have chosen $s$ points. The open balls of radius $1/8$
about these points are disjoint, since the distance between any two
centres exceeds $1/4$. Each ball lies in the ball of radius $9/8$
about the origin, since its centre has norm $1$. Identifying
$\mathbb C^d$ with $\mathbb R^{2d}$, we compare the volumes of
these balls. A ball of radius
$\rho$ has volume $\rho^{2d}$ times that of the unit ball, so
\[
 s(1/8)^{2d}\le (9/8)^{2d},\qquad s\le 9^{2d}.
\]
Thus the construction stops after finitely many steps. When it stops,
every point of the sphere is within distance $1/4$ of a chosen point,
as required.

Apply this construction to the two unit spheres in \eqref{eq:LM},
and denote the resulting nets by $\mathcal F$ and $\mathcal G$,
respectively. The two vector spaces have complex dimensions
\[
 d_{\cA}=|\mathcal I_{\cA}|=\sum_{a\in\cA}(a-1),\qquad
 d_{\cB}=|\mathcal I_{\cB}|=\sum_{b\in\cB}(b-1).
\]
Both are at most $1.04mA$. Hence the number $T$ of pairs of points
in the two nets satisfies
\[
 T=|\mathcal F||\mathcal G|\le 9^{2(d_{\cA}+d_{\cB})},
 \qquad \log(2T)\ll mA.
\]

Fix $u$. For each $r,z$ the sum inside the absolute value in
\eqref{eq:Lr} is linear in $f$ and conjugate linear in $g$.
Taking absolute values, then the supremum over $z$ and the average
over $r$, we see that $H_u$ satisfies the triangle inequality in
each variable. For nonzero vectors $x,y$, it also follows that
\[
 H_u(x,y)=\|x\|_2\|y\|_2\,
 H_u\left(\frac{x}{\|x\|_2},\frac{y}{\|y\|_2}\right)
 \le\|x\|_2\|y\|_2\,\mathcal L_M(u)
\]
by \eqref{eq:LM}. The bound holds trivially if either vector is zero.

Given unit vectors $f,g$, choose $f_0\in\mathcal F$ and
$g_0\in\mathcal G$ with
$\|f-f_0\|_2,\|g-g_0\|_2\le1/4$. We replace first $f$ by $f_0$
and then $g$ by $g_0$. This gives
\begin{align*}
 H_u(f,g)
 &\le H_u(f_0,g_0)+H_u(f-f_0,g)+H_u(f_0,g-g_0)\\
 &\le H_u(f_0,g_0)
   +\bigl(\|f-f_0\|_2\|g\|_2+\|f_0\|_2\|g-g_0\|_2\bigr)\mathcal L_M(u)\\
 &\le H_u(f_0,g_0)+\tfrac12\mathcal L_M(u).
\end{align*}
Each error is at most $\mathcal L_M(u)/4$. Taking the maximum over
the nets on the right and the supremum over $f,g$ on the left gives
\[
 \mathcal L_M(u)\le
 \max_{f_0\in\mathcal F,\,g_0\in\mathcal G}H_u(f_0,g_0)
 +\tfrac12\mathcal L_M(u).
\]
Subtracting $\mathcal L_M(u)/2$ from both sides gives
\begin{equation}\label{eq:net}
 \mathcal L_M(u)\le
 2\max_{f_0\in\mathcal F,\,g_0\in\mathcal G}H_u(f_0,g_0).
\end{equation}

The maximizing pair in \eqref{eq:net} may depend on $u$. Since
\eqref{eq:fixed} bounds each mean $\EE_u H_u(f_0,g_0)$, it remains
to estimate the largest deviation from the mean over all pairs
$(f_0,g_0)\in\mathcal F\times\mathcal G$.

Fix one pair $f_0,g_0$ and put
\[
 Y_r=L_r(u;f_0,g_0)-\EE_u L_r(u;f_0,g_0),\qquad
 Z_{f_0,g_0}=H_u(f_0,g_0)-\EE_u H_u(f_0,g_0)=\frac1k\sum_r Y_r.
\]
For fixed $f_0,g_0$ the quantity $L_r(u;f_0,g_0)$ depends on $u$
only through $u\bmod r$, even after taking the supremum over $z$.
Since $u$ is uniform on $\mathcal U_J$ and $J=\prod_{r\in\cR}r$,
the Chinese remainder theorem shows that the $Y_r$ are independent.
By the initial bound in Section~\ref{sec:fixed} and $v_r\le1$,
\[
 0\le L_r(u;f_0,g_0)\le M_Gm,\qquad |Y_r|\le M_Gm.
\]
Each $Y_r$ has mean zero. Applying \eqref{eq:mgf} with $\pm t/k$
to the $k$ factors gives
\[
 \EE_u\exp(\pm tZ_{f_0,g_0})
 =\prod_r\EE_u\exp(\pm tY_r/k)
 \le\prod_r\exp\left(\frac{t^2M_G^2m^2}{2k^2}\right)
 =\exp\left(\frac{t^2M_G^2m^2}{2k}\right).
\]

For $t>0$, Jensen's inequality gives
\begin{align*}
 \EE_u\max_{f_0,g_0}|Z_{f_0,g_0}|
 &\le\frac1t\log\EE_u\exp\left(t\max_{f_0,g_0}|Z_{f_0,g_0}|\right)\\
 &\le\frac1t\log\sum_{f_0,g_0}\EE_u
       \bigl(e^{tZ_{f_0,g_0}}+e^{-tZ_{f_0,g_0}}\bigr)\\
 &\le\frac{\log(2T)}t+\frac{tM_G^2m^2}{2k}.
\end{align*}
Here we used $e^{t|x|}\le e^{tx}+e^{-tx}$ for each of the $T$ pairs.
No independence between different pairs is needed. Taking
$t=\sqrt{2k\log(2T)}/(M_Gm)$, we obtain
\[
 \EE_u\max_{f_0,g_0}|Z_{f_0,g_0}|
 \le M_Gm\sqrt{\frac{2\log(2T)}k}
 \ll_G m\sqrt{\frac{mA}k}\ll_G A^{-3},
\]
since $m\ll A$ and $k=A^{10}\varphi(W)\ge A^{10}$.

Separating the means from the deviations in \eqref{eq:net} and using
\eqref{eq:fixed}, we obtain
\begin{align*}
 \EE_u\mathcal L_M(u)
 &\le 2\max_{f_0,g_0}\EE_u H_u(f_0,g_0)
      +2\EE_u\max_{f_0,g_0}|Z_{f_0,g_0}|\\
 &\ll_G\frac{\sqrt{\log W}}A+A^{-3}
 \ll_G\frac{\sqrt{\log W}}A.
\end{align*}
This proves \eqref{eq:Lgoal} uniformly in $M$.

\subsection{Summation over the edges}\label{sec:shifts}
We now return to $\mathcal B_G(M;U,V)$. For fixed $M,r,a,b$, the
determinant condition \eqref{eq:det} gives a shift in the
summation variable $h$ of Section~\ref{sec:construction}. Fourier
inversion will allow us to apply \eqref{eq:Lgoal} to the resulting sum.

\begin{proof}[Proof of Proposition~\ref{prop:bilinear}]
Fix $M\in\cM$ and $(U,V)\in\Omega$, and put $u=U\bmod J$.
For $(a,i)\in\mathcal I_{\cA}$, $(b,j)\in\mathcal I_{\cB}$ and
$h\in\mathbb Z$, put
\begin{align*}
 x_{a,i}(h)&=
 \begin{cases}
  \alpha_{(a,ah+i)},& (a,ah+i)\in\cV_a,\\
  0,&\text{otherwise},
 \end{cases}\\
 y_{b,j}(h)&=
 \begin{cases}
  \beta_{(b,bh+j)},& (b,bh+j)\in\cV_b,\\
  0,&\text{otherwise}.
 \end{cases}
\end{align*}
In particular, both sequences vanish outside $0\le h<H$.

Fix $a,b,r$ and write $t=ah+i$ and $s=bh'+j$. By \eqref{eq:res}
the residues $i,j$ are uniquely determined, and by \eqref{eq:shift}
the equation $as-bt=d_r$ is equivalent to
\[
 h'=h+L_{ab,r},\qquad L_{ab,r}=\frac{d_r}{ab}+\frac ia-\frac jb.
\]
Thus each $h$ for which $(a,ah+i)\in\cV_a$ and
$(b,b(h+L_{ab,r})+j)\in\cV_b$ gives one edge, and every edge with
these $a,b,r$ arises in this way exactly once. Since we have extended
the sequences by zero, we may sum over all integers $h$. Hence
\[
 \mathcal B_G(M;U,V)
 =\sum_r\sum_{a,b}G(C_{r,ab}(u))
   \sum_{h\in\mathbb Z}x_{a,i}(h)\overline{y_{b,j}(h+L_{ab,r})}.
\]

For a finitely supported sequence $x$ on $\mathbb Z$ write
$\widehat x(\theta)=\sum_h x(h)\e(h\theta)$. For any two such
sequences $x,y$ and any integer $L$, we have
\begin{align*}
 \int_0^1\widehat x(\theta)\overline{\widehat y(\theta)}
                \e(L\theta)\,d\theta
 &=\sum_{h,h'}x(h)\overline{y(h')}
        \int_0^1\e\bigl((h-h'+L)\theta\bigr)\,d\theta\\
 &=\sum_h x(h)\overline{y(h+L)},
\end{align*}
since the integral is $1$ if $h-h'+L=0$ and $0$ otherwise.
For $L=L_{ab,r}$ we have
\[
 \e(\theta L_{ab,r})
 =\e(\theta i/a)\overline{\e(\theta j/b)}\,
   \e\left(\frac{\theta d_r}{ab}\right).
\]
We absorb the first two factors into the Fourier transforms by putting
\[
 f_{a,i}(\theta)=\e(\theta i/a)\widehat x_{a,i}(\theta),\qquad
 g_{b,j}(\theta)=\e(\theta j/b)\widehat y_{b,j}(\theta).
\]
It follows that
\[
 \mathcal B_G(M;U,V)
 =\int_0^1\sum_r\sum_{a,b}G(C_{r,ab}(u))
    f_{a,i}(\theta)\overline{g_{b,j}(\theta)}
    \e\left(\frac{\theta d_r}{ab}\right)\,d\theta.
\]

Fix $\theta$. For each $r$ choose $0\le z_r<W$ with
$\theta d_r-z_r\in W\mathbb Z$. Since $ab\mid W$, we have
\[
 \e\left(\frac{\theta d_r}{ab}\right)
 =\e\left(\frac{z_r}{ab}\right)
 \qquad(a\in\cA,\ b\in\cB).
\]
Thus the same $z_r$ works for every $a,b$ in the sum for this $r$.
Although the indices $i,j$ in \eqref{eq:res} depend on $a,b,r$,
the vectors $f(\theta),g(\theta)$ are common to all $r$.
By the triangle inequality in $r$ and \eqref{eq:Lr}, the absolute
value of the integrand is at most
\begin{align*}
 \sum_r L_r(u;f(\theta),g(\theta))
 &=kH_u(f(\theta),g(\theta))\\
 &\le k\mathcal L_M(u)\|f(\theta)\|_2\|g(\theta)\|_2.
\end{align*}
Here $k$ comes from the normalization in $H_u$. For the inequality
we apply \eqref{eq:LM} after dividing each vector by its norm.
If either vector vanishes, the sum is zero.

Integrating and applying Cauchy--Schwarz in $\theta$, we obtain
\begin{align*}
 |\mathcal B_G(M;U,V)|
 &\le k\mathcal L_M(u)\int_0^1\|f(\theta)\|_2\|g(\theta)\|_2\,d\theta\\
 &\le k\mathcal L_M(u)
   \left(\int_0^1\|f(\theta)\|_2^2\,d\theta\right)^{1/2}
   \left(\int_0^1\|g(\theta)\|_2^2\,d\theta\right)^{1/2}.
\end{align*}
The factors $\e(\theta i/a)$ and $\e(\theta j/b)$ have absolute
value $1$. Hence Parseval's formula gives
\begin{align*}
 \int_0^1\|f(\theta)\|_2^2\,d\theta
 &=\sum_{(a,i)\in\mathcal I_{\cA}}\int_0^1
                  |\widehat x_{a,i}(\theta)|^2\,d\theta\\
 &=\sum_{(a,i)\in\mathcal I_{\cA}}\sum_h |x_{a,i}(h)|^2
 =\sum_{v\in\cV_{\cA}}|\alpha_v|^2\\
 &\le|\cV_{\cA}|\le H\sum_{a\in\cA}(a-1)\le1.04mAH.
\end{align*}
Here each left vertex occurs exactly once, since $t$ has a unique
representation $ah+i$ with $1\le i<a$ for $(a,t)\in\cV_a$.
Similarly,
\[
 \int_0^1\|g(\theta)\|_2^2\,d\theta
 =\sum_{w\in\cV_{\cB}}|\beta_w|^2\le1.04mAH.
\]
We conclude that
\[
 |\mathcal B_G(M;U,V)|\le 1.04kmAH\,\mathcal L_M(U\bmod J).
\]

The vertex values may depend on the whole configuration $(U,V)$.
The upper bound, however, depends on the configuration only through
$U\bmod J$. Since $\mathcal L_M$ is nonnegative, we may apply
\eqref{eq:transfer} and then \eqref{eq:Lgoal} to obtain
\begin{align*}
 \EE_\Omega|\mathcal B_G(M;U,V)|
 &\ll kmAH\,\EE_\Omega\mathcal L_M(U\bmod J)\\
 &\ll kmAH\,\EE_u\mathcal L_M(u)
 \ll_G kmH\sqrt{\log W}.
\end{align*}
This bound is uniform in $M$. Summing over the $B$ choices of $M$
and using $E\ge0.9Bm^2kH$ from \eqref{eq:count}, we get
\[
 \frac1E\sum_{M\in\cM}\EE_\Omega|\mathcal B_G(M;U,V)|
 \ll_G\frac{BkmH\sqrt{\log W}}{Bm^2kH}
 =\frac{\sqrt{\log W}}m.
\]
By \eqref{eq:aprimes}, $\sqrt{\log W}/m\ll(\log A)/\sqrt A$.
This proves \eqref{eq:bilinear}.
\end{proof}

We now take $G(t)=t$ and the vertex values of
Section~\ref{sec:bilinear}. Each of the two vertex values contains
a factor $1/2$, so \eqref{eq:mean} and \eqref{eq:crt} give
\[
 \frac{T_X}{W_X}=\frac4E\sum_{M\in\cM}\EE_\Omega\mathcal B_G(M;U,V).
\]
We keep the sum over the edges for each $M$ intact when taking
absolute values. Proposition~\ref{prop:bilinear} then gives
\begin{equation}\label{eq:firstmoment}
 \frac{|T_X|}{W_X}
 \le\frac4E\sum_{M\in\cM}\EE_\Omega|\mathcal B_G(M;U,V)|
 \ll\frac{\log A}{\sqrt A}=o(1),
\end{equation}
since $A=A(X)\to\infty$ with $X$. This gives $T_X=o(W_X)$.
To deduce $T_X=o(A_X)$, it remains to prove the lower bound
$A_X\gg W_X$. We do this in the next section.

\section{A lower bound for the weighted sum of absolute values}\label{sec:absolute}

By \eqref{eq:mean} and \eqref{eq:crt}, we have
\[
 \frac{A_X}{W_X}
 =\frac1E\sum_{(M,r,v,w)\in\cE}
   \EE_\Omega\left|Z_r(abU^2)Z_{P_v}(MV/a)Z_{P_w}(MV/b)\right|,
\]
where $v=(a,t)$ and $w=(b,s)$. For a fixed configuration, the factor
at a given vertex depends on the edge only through $M$. We first
count the values of $M$ for which this factor is small.

\subsection{A polynomial majorant for small values}\label{sec:majorant}
Put
\[
 \epsilon=\frac1{100},\qquad \delta=10^{-6},\qquad j_0=10^{10}.
\]
Fix $(U,V)\in\Omega$. We call a vertex $v=(a,t)\in\cV$ \emph{exceptional} if
\begin{equation}\label{eq:exception}
 \#\{M\in\cM:|Z_{P_v}(MV/a)|<\delta\}\ge\epsilon B.
\end{equation}
Here $a$ may belong to either $\cA$ or $\cB$, and the count is over
all $B$ elements of $\cM$. Let $\Omega_0$ be the set of configurations
for which at least one vertex is exceptional. Our first aim is to prove
\begin{equation}\label{eq:bad}
 |\Omega_0|=o(N).
\end{equation}

We~\cite[\S\S4.1--4.2]{LZThree} used
a polynomial majorant together with Selberg's
upper bound sieve to count primes for which a
local Kloosterman factor is small. Here we have
to treat $B$ dilates simultaneously and sieve
the remaining $D-1$ linear forms.

Fix a vertex $v=(a,t)$ and a prime $Y<P\le1.08Y$. We wish to bound
the number of configurations for which $P_v=P$ and $v$ is exceptional.
Since $P_v=aU+tV$, the condition $P_v=P$ determines $U=(P-tV)/a$
once $V$ is given. The condition \eqref{eq:exception} now depends
only on $V$. We shall majorize its indicator by a function of $V$
which we can sum over arithmetic progressions.

For this purpose put
\[
 F_0(x)=(1-x^2/4)^{j_0},\qquad F(x)=1+2F_0(x).
\]
We have $F(x)\ge1$ for $|x|\le2$. For $|x|\le\delta$, Bernoulli's
inequality gives
\[
 F_0(x)\ge1-\frac{j_0x^2}{4}\ge1-\frac{j_0\delta^2}{4}
 >\frac12,\qquad F(x)>2.
\]
For each integer $1\le V\le Y$ define
\[
 \mathcal H_{v,P}(V)=2^{-\epsilon B}
     \prod_{M\in\cM}F\bigl(Z_P(MV/a)\bigr).
\]
All the arguments $MV/a$ are nonzero modulo $P$. Indeed,
$a\le1.04A<Y<P$, and by \eqref{eq:dbound}, \eqref{eq:count} and
\eqref{eq:scale}, we have $D\ge H\ge2R$ and
\[
 0<2M<2RH\le H^2\le D^2<Y<P.
\]

Suppose that $(U,V)\in\Omega$, $P_v=P$ and $v$ is exceptional.
By \eqref{eq:exception} at least $\epsilon B$ factors in the product
are greater than $2$. All the others are at least $1$ by Weil's
bound. The product therefore exceeds $2^{\epsilon B}$, so that
$\mathcal H_{v,P}(V)>1$ even after multiplication by $2^{-\epsilon B}$.
Thus for every $(U,V)\in\Omega$ we have
\[
 \one_{\{P_v=P,\ v\ \mathrm{exceptional}\}}
 \le \one_{\{\mathcal H_{v,P}(V)>1\}}
 \le \mathcal H_{v,P}(V).
\]
We use $\mathcal H_{v,P}(V)>1$ only as a necessary condition when
counting configurations with $P_v=P$ and $v$ exceptional.

The advantage of this choice of $F$ is that its mean with respect
to $\nu$ is close to $1$. Indeed, $\nu$ has total mass $1$ and
density at most $1/\pi$. Using $1-x^2/4\le e^{-x^2/4}$ on $[-2,2]$,
we obtain
\[
 \int F\,d\nu=1+2\int F_0\,d\nu
 \le 1+\frac2\pi\int_{\mathbb R}e^{-j_0x^2/4}\,dx
 =1+\frac4{\sqrt{\pi j_0}}.
\]
The coefficient of the main term in the next lemma is
\begin{equation}\label{eq:mu}
 \mu_B:=2^{-\epsilon B}\left(\int F\,d\nu\right)^B
 \le e^{-0.006B}.
\end{equation}
Indeed, by $\log(1+y)\le y$ for $y\ge0$,
\[
 \frac{\log\mu_B}{B}
 =-\epsilon\log2+\log\int F\,d\nu
 \le-\epsilon\log2+\frac4{\sqrt{\pi j_0}}<-0.006.
\]

\begin{lemma}\label{lem:majorant}
Let $v=(a,t)\in\cV$ and let $P$ be a prime with $Y<P\le1.08Y$.
For every nonempty arithmetic progression of integers
\[
 I=\{V_0+dh:1\le h\le L\}\subseteq[1,Y],\qquad (d,P)=1,
\]
we have
\begin{equation}\label{eq:common}
 \sum_{V\in I}\mathcal H_{v,P}(V)
 =\mu_B|I|+O\bigl(C_F^B\sqrt Y\log Y\bigr),
\end{equation}
where $\mu_B$ is given by \eqref{eq:mu} and $C_F$ is the constant
in Lemma~\ref{lem:ap}. The implied constant is absolute.
\end{lemma}

\begin{proof}
We apply Lemma~\ref{lem:ap} with
\[
 p=P,\qquad u=V,\qquad s=B,\qquad b_0=2,\qquad L=|I|.
\]
We index the $B$ factors by $M\in\cM$ and take
\[
 c_M=(a/M)^2\in\F_P^\times,\qquad
 T_M(V)=J_P(c_MV^{-2})=Z_P(MV/a).
\]
To check that the $c_M$ are distinct, suppose that $c_M=c_{M'}$.
Then $P\mid(M-M')(M+M')$. Since $0<M,M'<P/2$, we have
$0<M+M'<P$ and $|M-M'|<P$. Hence $M=M'$.

Also, $I\subseteq[1,Y]$ and $Y<P$, so its elements are distinct
and nonzero modulo $P$, and $L\le Y<P$. As $P\nmid d$, reduction
modulo $P$ gives a progression of the required form in $\F_P^\times$.
Thus \eqref{eq:ap} gives
\[
 \sum_{V\in I}\prod_{M\in\cM}F\bigl(Z_P(MV/a)\bigr)
 =|I|\left(\int F\,d\nu\right)^B
  +O\bigl(C_F^B\sqrt P\log(2P)\bigr).
\]
Multiplying by $2^{-\epsilon B}$ gives the main term in
\eqref{eq:common} by \eqref{eq:mu}. Since $2^{-\epsilon B}\le1$
and $P\asymp Y$, the error term is as stated.
\end{proof}

For short progressions the error in \eqref{eq:common} may exceed
the main term. For the sieve below it is important that $\mu_B$
is independent of the first term, common difference and length of $I$.

\subsection{The sieve with one prime fixed}\label{sec:sieve}
For $v=(a,t)$ and $P$ as in Lemma~\ref{lem:majorant}, put
\[
 N_0(v,P)=\#\{(U,V)\in\Omega:P_v=P,\ v\text{ is exceptional}\}.
\]
Lemma~\ref{lem:majorant} estimates sums over arithmetic progressions
in $V$. To apply it to $N_0(v,P)$, we first express this count in
terms of $V$ alone. We then use the primality of the other $D-1$
values $P_w$ to exclude certain residue classes of $V$.

For each integer $V$ put $U_V=(P-tV)/a$ and let
\[
 S_{v,P}=\{V\in\mathbb Z:U_V\in\mathbb Z,\ (U_V,V)\in\Omega,\
                  v\text{ is exceptional for }(U_V,V)\}.
\]
Since $P_v=aU+tV$, every configuration counted by $N_0(v,P)$
satisfies $U=U_V$. Conversely, every $V\in S_{v,P}$ gives the
configuration $(U_V,V)$ with $P_v=P$. Thus the map $(U,V)\mapsto V$
is a bijection onto $S_{v,P}$, with inverse $V\mapsto(U_V,V)$.
By \eqref{eq:Omega} we have $S_{v,P}\subseteq[1,Y]$, so
\[
 N_0(v,P)=|S_{v,P}|=\sum_{1\le V\le Y}\one_{S_{v,P}}(V).
\]
So far we have retained all the conditions in \eqref{eq:Omega}.

For $U_V\in\mathbb Z$ and $w=(c,s)\in\cV\setminus\{v\}$, write
$P_w=cU_V+sV$, whether or not this value is prime. Then
\begin{equation}\label{eq:forms}
 aP_w=a(cU_V+sV)=cP+(as-ct)V.
\end{equation}
If $V\in S_{v,P}$, then $P_w$ is prime and $P_w>cU_V>Y$ by
\eqref{eq:Omega} and $c\ge A$. Thus any prime $\ell<Y$ dividing
$P_w$ rules out $V$. Solving $P_w\equiv0\pmod\ell$ will allow
us to exclude an entire residue class of $V$ at once.

We use the primes in the product
\[
 z=Y^{1/16},\qquad \mathcal P=\prod_{D^3<\ell\le z}\ell.
\]
By \eqref{eq:growth}, $\log z=(\log Y)/16\gg D^{10}$, so $z>D^3$
for sufficiently large $X$. The lower limit ensures that for each
prime $\ell\mid\mathcal P$ both $a$ and $as-ct$ are invertible
modulo $\ell$. Indeed, by \eqref{eq:dets} and \eqref{eq:scale},
\[
 a\le1.04A<3A^2H<D^3<\ell,\qquad
 0<|as-ct|<3A^2H<D^3.
\]
Hence for $U_V\in\mathbb Z$ we have
\begin{align*}
 \ell\mid P_w
 &\quad\Longleftrightarrow\quad cP+(as-ct)V\equiv0\pmod\ell\\
 &\quad\Longleftrightarrow\quad V\equiv-cP(as-ct)^{-1}\pmod\ell.
\end{align*}
The last congruence makes sense for all $V\in\mathbb Z$. Put
\[
 \cR_\ell=\{-cP(as-ct)^{-1}\bmod\ell:
                 w=(c,s)\in\cV,\ w\ne v\}.
\]

We now count the residue classes in $\cR_\ell$, following
the argument in the proof of \cite[Theorem~2.5]{Ford}.
Each of the $h_0=D-1$ vertices $w\ne v$ gives one class.
If $w_1=(c_1,s_1)$ and $w_2=(c_2,s_2)$ give the same class,
clearing the denominators gives
\[
 P\bigl(c_1(as_2-c_2t)-c_2(as_1-c_1t)\bigr)
 =aP(c_1s_2-c_2s_1)\equiv0\pmod\ell.
\]
Since $a<\ell\le z<Y<P$ and $P$ is prime, $\ell\mid\det(w_1,w_2)$.
For distinct vertices this contradicts
$0<|\det(w_1,w_2)|<D^3<\ell$ by \eqref{eq:dets}. Hence $|\cR_\ell|=h_0$.

We have proved that for $U_V\in\mathbb Z$,
\[
 \left.
 \begin{gathered}
  P_w\text{ is prime and }P_w>Y\\
  \text{for every }w\in\cV\setminus\{v\}
 \end{gathered}
 \right\}
 \quad\Longrightarrow\quad
 V\bmod\ell\notin\cR_\ell
 \quad\text{for every prime }\ell\mid\mathcal P.
\]
For values $P_w>Y$ this is a necessary condition for simultaneous
primality. It is not sufficient, since a composite value of $P_w$
may have no prime divisor in $(D^3,z]$.

Write $\one_{\cR_\ell}(V)=\one_{\{V\bmod\ell\in\cR_\ell\}}$. Then
\[
 \prod_{\ell\mid\mathcal P}\bigl(1-\one_{\cR_\ell}(V)\bigr)
 =\one_{\{V\bmod\ell\notin\cR_\ell\ \text{for every prime }\ell\mid\mathcal P\}}.
\]
For $V\in S_{v,P}$ this product is $1$ and
$\mathcal H_{v,P}(V)>1$ by Section~\ref{sec:majorant}.
For all other $V$ the right-hand side below is nonnegative. Hence
for $1\le V\le Y$,
\[
 \one_{S_{v,P}}(V)\le
 \mathcal H_{v,P}(V)\prod_{\ell\mid\mathcal P}
                         \bigl(1-\one_{\cR_\ell}(V)\bigr).
\]
Summing over $V$ gives
\begin{equation}\label{eq:sift}
 N_0(v,P)\le\sum_{1\le V\le Y}\mathcal H_{v,P}(V)
       \prod_{\ell\mid\mathcal P}\bigl(1-\one_{\cR_\ell}(V)\bigr).
\end{equation}
In this upper bound we have also dropped the condition
$U_V\in\mathbb Z$ and the interval and congruence conditions
in \eqref{eq:Omega}.

Expanding the product in \eqref{eq:sift} directly would introduce
all divisors of $\mathcal P$. Following Selberg, we shall bound it
by the square of a sum over divisors $d\le z$. On expanding the
square we shall only encounter moduli $[d,e]\le z^2$.

For each $d\mid\mathcal P$ put
\[
 \cR_d=\{x\bmod d:x\bmod\ell\in\cR_\ell
                  \text{ for every prime }\ell\mid d\},
 \qquad \one_{\cR_d}(V)=\one_{\{V\bmod d\in\cR_d\}}.
\]
We have $\one_{\cR_1}(V)=1$. There are $h_0$ choices at each prime
$\ell\mid d$, so the Chinese remainder theorem gives
$|\cR_d|=h_0^{\omega(d)}$. Combining the conditions for $d$ and $e$ gives
\[
 \one_{\cR_d}(V)\one_{\cR_e}(V)=\one_{\cR_{[d,e]}}(V).
\]

Let $d,e,b,j$ run over the positive divisors of $\mathcal P$. Put
\[
 g(d)=\frac{|\cR_d|}{d}=\frac{h_0^{\omega(d)}}d,\qquad
 f(d)=\prod_{\ell\mid d}\frac{h_0}{\ell-h_0},\qquad
 \mathscr G=\sum_{d\le z}f(d).
\]
Here $g(1)=f(1)=1$. The proportion $g([d,e])$ of classes in
$\cR_{[d,e]}$ will occur in the main term when we apply
\eqref{eq:common}. For $d\le z$ we take the usual Selberg sieve weights
(see Ford \cite[(4.4) and Theorem~4.1]{Ford})
\begin{equation}\label{eq:lambda}
 \lambda_d=\frac{\mu(d)f(d)}{g(d)\mathscr G}
       \sum_{\substack{b\le z/d\\(b,d)=1}}f(b).
\end{equation}

\begin{lemma}\label{lem:selberg}
The weights in \eqref{eq:lambda} satisfy
\begin{equation}\label{eq:selberg}
 \lambda_1=1,\qquad |\lambda_d|\le1,\qquad
 \sum_{d,e\le z}\lambda_d\lambda_e\,g([d,e])=\frac1{\mathscr G}.
\end{equation}
\end{lemma}

\begin{proof}
Clearly $\lambda_1=1$. Since $d$ is squarefree and
$f(\ell)=g(\ell)/(1-g(\ell))$, we have
\[
 \frac{f(d)}{g(d)}=\prod_{\ell\mid d}(1+f(\ell))
 =\sum_{j\mid d}f(j).
\]
It follows that
\[
 |\lambda_d|\mathscr G
 =\sum_{\substack{b\le z/d\\(b,d)=1}}\ \sum_{j\mid d}f(jb)
 \le\mathscr G.
\]
Indeed, $jb\le z$ and $(jb,d)=j$, so each product determines $j$
and then $b$.

For $j\le z$ put $S_j=\sum_{d\le z,\,j\mid d}\lambda_d g(d)$.
Substituting \eqref{eq:lambda} and grouping the terms by $n=db$,
we get
\[
 \mathscr G S_j
 =\sum_{\substack{n\le z,\ n\mid\mathcal P\\ j\mid n}}f(n)
       \sum_{j\mid d\mid n}\mu(d)=\mu(j)f(j).
\]
Here $(b,d)=1$ gives $f(d)f(b)=f(n)$, and since $n$ is squarefree,
the inner sum is $\mu(j)\sum_{t\mid n/j}\mu(t)$, which vanishes
unless $n=j$. Also $1/g(\ell)=1+1/f(\ell)$, whence
\[
 g([d,e])=\frac{g(d)g(e)}{g((d,e))}
 =g(d)g(e)\sum_{j\mid(d,e)}\frac1{f(j)}.
\]
Changing the order of summation, we obtain
\[
 \sum_{d,e\le z}\lambda_d\lambda_e g([d,e])
 =\sum_{j\le z}\frac{S_j^2}{f(j)}
 =\frac1{\mathscr G^2}\sum_{j\le z}f(j)
 =\frac1{\mathscr G}.\qedhere
\]
\end{proof}

We return to \eqref{eq:sift}. Suppose that
\[
 V\bmod\ell\notin\cR_\ell\qquad
       \text{for every prime }\ell\mid\mathcal P,
\]
so that $\one_{\cR_d}(V)=0$ for every $d>1$ dividing $\mathcal P$.
Only the term $d=1$ remains, and
\[
 \sum_{d\le z}\lambda_d\one_{\cR_d}(V)
 =\lambda_1\one_{\cR_1}(V)=1.
\]
If $V\bmod\ell\in\cR_\ell$ for some $\ell\mid\mathcal P$, the product
in \eqref{eq:sift} vanishes. In either case,
\[
 \prod_{\ell\mid\mathcal P}\bigl(1-\one_{\cR_\ell}(V)\bigr)
 \le\left(\sum_{d\le z}\lambda_d\one_{\cR_d}(V)\right)^2.
\]
Since $\mathcal H_{v,P}(V)\ge0$, we may use this inequality in
\eqref{eq:sift}. Expanding the square and combining the two
congruence conditions modulo $[d,e]$, we obtain
\[
 N_0(v,P)\le\sum_{d,e\le z}\lambda_d\lambda_e
   \sum_{\substack{1\le V\le Y\\ V\bmod [d,e]\in\cR_{[d,e]}}}
       \mathcal H_{v,P}(V).
\]

Put $m'=[d,e]$. Since $m'\le de\le z^2=Y^{1/8}<Y<P$, each
residue class modulo $m'$ gives a nonempty arithmetic progression
in $[1,Y]$ of common difference $m'$ coprime to $P$ and length
$Y/m'+O(1)$. Lemma~\ref{lem:majorant} therefore gives, for each
$b'\in\cR_{m'}$,
\[
 \sum_{\substack{1\le V\le Y\\ V\equiv b'\bmod m'}}
       \mathcal H_{v,P}(V)
 =\mu_B\frac{Y}{m'}+O\bigl(C_F^B\sqrt Y\log Y\bigr).
\]
We have absorbed the error $O(\mu_B)$ in the count of the terms,
since $\mu_B\le1$ and $C_F\ge1$. The coefficient $\mu_B$ is the
same for every $b'$. Summing over the $|\cR_{m'}|$ classes gives
\[
 \sum_{\substack{1\le V\le Y\\ V\bmod m'\in\cR_{m'}}}
       \mathcal H_{v,P}(V)
 =\mu_B Yg(m')+O\bigl(|\cR_{m'}|C_F^B\sqrt Y\log Y\bigr).
\]

Keeping the signs of $\lambda_d\lambda_e$, we obtain from
\eqref{eq:selberg} the main term
\[
 \mu_B Y\sum_{d,e\le z}\lambda_d\lambda_e\,g([d,e])
 =\frac{\mu_B Y}{\mathscr G}.
\]
For the error terms we take absolute values. Since there are at
most $z^2$ pairs $(d,e)$ and $|\lambda_d|\le1$, we have
\[
 \sum_{d,e\le z}|\lambda_d\lambda_e|\,|\cR_{[d,e]}|
 \le\sum_{d,e\le z}[d,e]\le z^4.
\]
We conclude that, uniformly in $v$ and $P$,
\begin{equation}\label{eq:siftbound}
 N_0(v,P)\le\frac{\mu_B Y}{\mathscr G}
       +O\bigl(z^4 C_F^B\sqrt Y\log Y\bigr).
\end{equation}
It remains to give a lower bound for $\mathscr G$.

\subsection{A lower bound for the sieve sum}\label{sec:sievelower}
Recall that $h_0=D-1$ and $z=Y^{1/16}$. Since $h_0$ grows with $X$,
we keep track of the dependence on $D$ in the following estimate.

\begin{lemma}\label{lem:G}
For all sufficiently large $X$ we have
\begin{equation}\label{eq:Glower}
 \mathscr G\ge \exp(-CD\log D)(\log Y)^{D-1},
\end{equation}
where $C$ is an absolute constant.
\end{lemma}

\begin{proof}
For $d\mid\mathcal P$ we have
\[
 f(d)=\prod_{\ell\mid d}\frac{h_0}{\ell-h_0}
 \ge\frac{h_0^{\omega(d)}}d.
\]
Since $d$ is squarefree, $h_0^{\omega(d)}$ counts the ordered
factorizations $d=n_1\cdots n_{h_0}$ into positive integers, with
factors equal to $1$ allowed. Indeed, each prime dividing $d$ occurs
in exactly one of the $h_0$ factors. We shall count only those
factorizations in which every $n_i$ is at most $T=z^{1/h_0}$.
This ensures that $d\le z$.

To exclude primes at most $D^3$, put
\[
 Q_0=\prod_{\ell\le D^3}\ell,\qquad
 E_0=\sum_{\substack{1\le n\le T\\(n,Q_0)=1}}\frac1n.
\]
By \eqref{eq:growth},
\[
 \log T=\frac{\log Y}{16h_0}\gg\frac{L_x}{D}\ge D^9,
 \qquad \log Q_0\le D^3\log(D^3)=3D^3\log D.
\]
Thus $\log T\ge2\log(2Q_0)$ for sufficiently large $X$. Each full
interval $\bigl((j-1)Q_0,jQ_0\bigr]$ with $1\le j\le T/Q_0$ contains
$\varphi(Q_0)$ integers coprime to $Q_0$, each contributing at
least $1/(jQ_0)$ to $E_0$. Hence
\begin{equation}\label{eq:E0}
 E_0\ge\frac{\varphi(Q_0)}{Q_0}\sum_{1\le j\le T/Q_0}\frac1j
 \gg D^{-3}\log T.
\end{equation}
Here the sum is at least $\log(T/Q_0)\ge\tfrac12\log T$, and
\[
 \frac{\varphi(Q_0)}{Q_0}
 =\prod_{\ell\le D^3}\left(1-\frac1\ell\right)
 \ge\prod_{j=2}^{D^3}\left(1-\frac1j\right)=D^{-3}.
\]

We next show that at least half of the weight in $E_0^{h_0}$
comes from tuples with squarefree product. Choose $n_1,\ldots,n_{h_0}$
independently with
\[
 \PP(n_i=n)=\frac1{nE_0}\qquad(1\le n\le T,\ (n,Q_0)=1).
\]
For any prime $\ell>D^3$ and integer $j\ge1$, writing $n=\ell^j m$
and using $(\ell,Q_0)=1$, we get
\[
 \PP(\ell^j\mid n_i)
 =\frac1{\ell^j E_0}
   \sum_{\substack{1\le m\le T/\ell^j\\(m,Q_0)=1}}\frac1m
 \le\frac1{\ell^j}.
\]
If $\ell^2\mid n_1\cdots n_{h_0}$, then either $\ell^2\mid n_i$
for some $i$ or $\ell$ divides both $n_i$ and $n_{i'}$ for some
$i<i'$. For a given pair the latter event has probability at most
$\ell^{-2}$ by independence. Since all prime factors exceed $D^3$,
the union bound gives
\begin{align*}
 \PP(n_1\cdots n_{h_0}\text{ is not squarefree})
 &\le\left(h_0+\binom{h_0}{2}\right)\sum_{\ell>D^3}\frac1{\ell^2}\\
 &\le\frac{h_0(h_0+1)}2\sum_{m>D^3}\frac1{m^2}
 \le\frac{h_0(h_0+1)}{2D^3}<\frac12.
\end{align*}

Each ordered tuple with product $d$ has probability $1/(dE_0^{h_0})$.
If $d$ is squarefree, then $d\le T^{h_0}=z$ and all its prime
factors lie in $(D^3,z]$, so $d\mid\mathcal P$. The restrictions
$n_i\le T$ leave at most $h_0^{\omega(d)}$ tuples for each such $d$.
Grouping the tuples by their product, we obtain
\[
 \frac12 E_0^{h_0}
 \le E_0^{h_0}\PP(n_1\cdots n_{h_0}\text{ is squarefree})
 \le\sum_{\substack{d\le z\\d\mid\mathcal P}}\frac{h_0^{\omega(d)}}d
 \le\mathscr G.
\]
By \eqref{eq:E0} and $h_0=D-1$, we have
$E_0\gg D^{-3}(\log Y)/(16h_0)\gg D^{-4}\log Y$. Thus for some
absolute constant $c>0$,
\[
 \mathscr G\ge\tfrac12(cD^{-4}\log Y)^{D-1}
 \ge \exp(-CD\log D)(\log Y)^{D-1}.\qedhere
\]
\end{proof}

\subsection{Exceptional configurations and the sum of absolute values}\label{sec:badedges}
We first prove \eqref{eq:bad}. Each configuration in $\Omega_0$
is counted by $N_0(v,P)$ for every exceptional vertex $v$, with
$P=P_v$. Thus summing over $v$ and $P$ gives an upper bound for
$|\Omega_0|$. There are $D$ vertices and, by the prime number
theorem, $O(Y/\log Y)$ primes in $(Y,1.08Y]$. By \eqref{eq:siftbound},
\eqref{eq:mu} and $z^4=Y^{1/4}$, we obtain
\begin{align*}
 \frac{|\Omega_0|}{N}
 &\le\frac1N\sum_{v\in\cV}\ \sum_{Y<P\le1.08Y}N_0(v,P)\\
 &\ll\frac{DY}{N\log Y}
 \left(\frac{e^{-0.006B}Y}{\mathscr G}+C_F^B Y^{3/4}\log Y\right).
\end{align*}
For the first term we use Lemma~\ref{lem:G}. Together with the
factor $1/\log Y$ from the prime count, this gives a factor
$(\log Y)^{-D}$. Using also $N\ge D^{-D L_D}Y^2/L_x^D$
from \eqref{eq:tests} in both terms, we get
\begin{equation}\label{eq:errors}
 \frac{|\Omega_0|}{N}
 \ll D^{1+D L_D}e^{-0.006B+CD\log D}
       \left(\frac{L_x}{\log Y}\right)^D
    + D^{1+D L_D}C_F^B L_x^D Y^{-1/4}.
\end{equation}
Since $L_D=\lceil\log_2 D\rceil$ and $\log Y\asymp L_x$, the
logarithm of the first term on the right is
\[
 -0.006B+O\bigl(D(\log D)^2\bigr).
\]
This tends to $-\infty$ by \eqref{eq:Rchoice}, since $B\ge D L_D^4$
and $D\to\infty$. The logarithm of the second term is
\begin{align*}
 &-\tfrac14\log Y+O_F\bigl(B+D(\log D)^2+D\log L_x\bigr)\\
 &\qquad=-\tfrac14\log Y+o(\log Y),
\end{align*}
as $F$ is fixed and $B+D\le L_x^{1/10}$ by \eqref{eq:growth}.
This proves $|\Omega_0|=o(N)$.

We next count the edges $(M,r,v,w)$ for which the factor modulo
$P_v$ or the factor modulo $P_w$ is small. Fix $(U,V)\in\Omega\setminus\Omega_0$.
For each vertex $v=(a,t)$ on either side put
\[
 \cB_v=\{M\in\cM:|Z_{P_v}(MV/a)|<\delta\}.
\]
By \eqref{eq:exception} we have $|\cB_v|<\epsilon B$ for every
$v$. These sets may still be nonempty. Indeed, a vertex is
exceptional only when its factor is small for at least $\epsilon B$
values of $M$, whereas an edge involves just one value of $M$.

For this configuration we call an edge $(M,r,v,w)$ \emph{bad} if
$M\in\cB_v\cup\cB_w$. Thus for $v=(a,t)$ and $w=(b,s)$ the edge
is bad if
\[
 |Z_{P_v}(MV/a)|<\delta\qquad\text{or}\qquad
 |Z_{P_w}(MV/b)|<\delta.
\]
Write $\cE_{\rm bad}(U,V)$ for the set of these edges. For each
$M\in\cB_v$ all $\deg_M(v)$ edges incident to $v$ in the graph
for $M$ are bad. Summing over both vertex classes counts each bad
edge at least once, and twice if both factors are small. Hence
by \eqref{eq:count},
\[
 |\cE_{\rm bad}(U,V)|
 \le\sum_{v\in\cV}\sum_{M\in\cB_v}\deg_M(v)
 \le D\epsilon B\,\frac{mk}{A-1}.
\]
Using $D\le2.1mAH$ and $E\ge0.9Bm^2kH$ from \eqref{eq:count},
we obtain for every $(U,V)\in\Omega\setminus\Omega_0$,
\begin{equation}\label{eq:badedge}
 \frac{|\cE_{\rm bad}(U,V)|}{E}
 \le\frac{D\epsilon Bmk}{(A-1)E}
 \le\frac{2.1}{0.9}\frac{\epsilon A}{A-1}<0.03.
\end{equation}

On every remaining edge the factors modulo $P_v$ and $P_w$ both
have absolute value at least $\delta$. To handle the factor modulo $r$,
we first estimate the mean of its absolute value over \emph{all}
configurations for a fixed edge. We then bound the loss from
omitting exceptional configurations and bad edges.

Fix $e=(M,r,v,w)\in\cE$ and let $a,b$ be the first coordinates
of $v,w$, respectively.
Under $\EE_u$ the residue $u\bmod r$ is uniform on $\F_r^\times$.
Since $Z_r(ab u^2)=J_r((ab)^{-2}u^{-4})$, we apply
Lemma~\ref{lem:moment} with
\[
 p=r,\qquad s=1,\qquad c_1=(ab)^{-2},\qquad b_0=4,\qquad a_1=2.
\]
By \eqref{eq:moment} and $\int x^2\,d\nu(x)=1$,
\[
 \left|\EE_u Z_r(ab u^2)^2-1\right|\le\frac{40}{\sqrt r}.
\]
By Weil's bound $|Z_r|\le2$, so $Z_r^2\le2|Z_r|$. Applying
\eqref{eq:transfer} to $u\mapsto|Z_r(ab u^2)|$, we obtain
\begin{align*}
 \EE_\Omega|Z_r(abU^2)|
 &\ge\tfrac12\EE_u|Z_r(ab u^2)|
 \ge\tfrac14\EE_u Z_r(ab u^2)^2\\
 &\ge\tfrac14\left(1-\frac{40}{\sqrt R}\right)\ge0.24
\end{align*}
for all sufficiently large $X$, uniformly in the edge, since
$r\ge R$ and $R\to\infty$.

The estimate just proved holds for each fixed edge, whereas
\eqref{eq:badedge} holds for each fixed configuration outside
$\Omega_0$. We combine the two estimates by summing over
$\Omega\times\cE$. Averaging over the edges gives
\[
 \frac1{NE}\sum_{((U,V),e)\in\Omega\times\cE}|Z_r(abU^2)|
 =\frac1E\sum_{(M,r,v,w)\in\cE}\EE_\Omega|Z_r(abU^2)|
 \ge0.24.
\]
We omit all edges for $(U,V)\in\Omega_0$ and only the bad edges
for each of the other configurations. Let $\mathcal D$ be the set
of omitted pairs. By \eqref{eq:badedge},
\begin{align*}
 |\mathcal D|
 &=|\Omega_0|E+
    \sum_{(U,V)\in\Omega\setminus\Omega_0}|\cE_{\rm bad}(U,V)|\\
 &\le|\Omega_0|E+0.03(N-|\Omega_0|)E.
\end{align*}
Each omitted pair contributes at most $2$ to the sum of
$|Z_r(abU^2)|$. Thus
\[
 \frac1{NE}\sum_{((U,V),e)\in\mathcal D}|Z_r(abU^2)|
 \le\frac{2|\mathcal D|}{NE}
 \le 2\frac{|\Omega_0|}{N}+2\cdot0.03.
\]
This bound requires no independence between the choice of the bad
edges and the values of $Z_r(abU^2)$.

For each pair outside $\mathcal D$, \eqref{eq:crt} gives
\[
 |K(rP_vP_w)|\ge\delta^2|Z_r(abU^2)|.
\]
All terms in the sum defining $A_X$ are nonnegative. Hence by
\eqref{eq:mean},
\[
 \frac{A_X}{W_X}
 \ge\frac{\delta^2}{NE}
 \sum_{((U,V),e)\in(\Omega\times\cE)\setminus\mathcal D}|Z_r(abU^2)|.
\]
The denominator is still $NE$, since we have only omitted terms
in taking a lower bound. The weights in \eqref{eq:weight} are
unchanged. Subtracting the contribution of $\mathcal D$ from the
sum over all pairs and using \eqref{eq:bad}, we obtain
\begin{align}
 \frac{A_X}{W_X}
 &\ge\delta^2\left(\frac1E\sum_{(M,r,v,w)\in\cE}
           \EE_\Omega|Z_r(abU^2)|
           -2\frac{|\Omega_0|}{N}-2\cdot0.03\right)\notag\\
 &\ge\delta^2\bigl(0.24-0.06-o(1)\bigr)
 \ge0.1\delta^2=10^{-13}.\label{eq:abslow}
\end{align}
On the other hand, each of the three factors in \eqref{eq:crt}
has absolute value at most $2$, so $A_X\le8W_X$.

\section{Proofs of the main results}\label{sec:proofs}

\subsection{The first moment and the weights of the two signs}
By \eqref{eq:mean}, \eqref{eq:firstmoment} and \eqref{eq:abslow}, we have
\[
 W_X=\frac X{\log X},\qquad 10^{-13}W_X\le A_X\le8W_X,\qquad
 \frac{|T_X|}{A_X}\ll\frac{\log A}{\sqrt A}=o(1).
\]
This proves \eqref{eq:main}. Since
$2|t|\one_{\{\sigma t>0\}}=|t|+\sigma t$ for $\sigma=\pm1$, we obtain
\begin{equation}\label{eq:positive}
 \sum_{\sigma K(n)>0}w_X(n)|K(n)|
 =\frac{A_X+\sigma T_X}{2}
 =\left(\frac12+o(1)\right)A_X.
\end{equation}
Thus each sign accounts for asymptotically half of $A_X$. To obtain
the corresponding assertion for $W_X$, we have to remove the factor
$|K(n)|$ from the sum on the left.

We first show that $K(n)\ne0$ on the support of $w_X$. Let
$\zeta_p=\e(1/p)$ and $\Phi_p(T)=1+T+\cdots+T^{p-1}$. Since
$\Phi_p(1)=p$, we have
\[
 \mathbb Z[\zeta_p]/(1-\zeta_p)
 \simeq\mathbb Z[T]/(\Phi_p(T),1-T)\simeq\F_p.
\]
For $z\in\F_p^\times$ each of the $p-1$ terms in
$S(z^{-1},z^{-1};p)$ is a power of $\zeta_p$. Hence
\[
 S(z^{-1},z^{-1};p)\equiv p-1\not\equiv0\pmod{1-\zeta_p}.
\]
Thus $Z_p(z)\ne0$, and \eqref{eq:crt} gives $K(n)\ne0$ whenever
$w_X(n)>0$. The weights of the two signs therefore add up to
$W_X$. Their difference is $\sum_n w_X(n)\sgn K(n)$, so it suffices
to show that this sum is $o(W_X)$.

For fixed $M$ and $(U,V)$, take the vertex values in
Proposition~\ref{prop:bilinear} to be
\[
 \alpha_v=\sgn Z_{P_v}(MV/a),\qquad
 \beta_w=\sgn Z_{P_w}(MV/b)
 \qquad(v=(a,t),\ w=(b,s)).
\]
We may put the value at any isolated vertex equal to zero.
By \eqref{eq:crt}, on every edge we have
\[
 \sgn K(rP_vP_w)=\sgn\bigl(C_{r,ab}(U)\bigr)\alpha_v\overline{\beta_w},
 \qquad C_{r,ab}(U)=Z_r(abU^2).
\]
Each vertex value is the same on all edges incident to that vertex.
Thus to apply Proposition~\ref{prop:bilinear} we need only approximate
the sign of the factor modulo $r$.

Fix $\tau>0$. We choose a real odd polynomial $G$ such that
\begin{equation}\label{eq:approx}
 \int|\sgn t-G(t)|\,d\nu(t)<\tau.
\end{equation}
Indeed, for $0<\lambda<1$ let $g_\lambda(t)=t/\lambda$ when
$|t|\le\lambda$ and $g_\lambda(t)=\sgn t$ otherwise. Since the
density of $\nu$ is at most $1/\pi$, we have
\[
 \int|\sgn t-g_\lambda(t)|\,d\nu(t)
 \le\nu([-\lambda,\lambda])\le\frac{2\lambda}{\pi}.
\]
Choose $\lambda$ so that $2\lambda/\pi<\tau/2$. By the Weierstrass
approximation theorem there is a real polynomial $P_0$ with
$\|P_0-g_\lambda\|_\infty<\tau/2$ on $[-2,2]$. Since $g_\lambda$ is
odd, the same bound holds for $G(t)=(P_0(t)-P_0(-t))/2$. This proves
\eqref{eq:approx}.

We next estimate the error in this approximation when we average
over $\Omega$. Put
\[
 h(t)=|\sgn t-G(t)|\quad(t\ne0),\qquad h(0)=1.
\]
Since $G(0)=0$, both one-sided limits of $h$ at zero are $1$.
Thus $h$ is continuous on $[-2,2]$. Since $\nu(\{0\})=0$, we still
have $\int h\,d\nu<\tau$ by \eqref{eq:approx}. Also, $C_{r,ab}(u)$
never vanishes, so the choice of $h(0)$ has no effect on our averages.

We first average over $u\in\mathcal U_J$. To pass from the moment
estimate \eqref{eq:moment} to an estimate for $h$, we approximate $h$
uniformly on $[-2,2]$ by polynomials.

Under $\EE_u$ the residue $u\bmod r$ is uniform on $\F_r^\times$.
Since $C_{r,ab}(u)=J_r((ab)^{-2}u^{-4})$, we apply Lemma~\ref{lem:moment}
with $p=r$, $s=1$, $c_1=(ab)^{-2}$, $b_0=4$ and $a_1=j$.
For any fixed real polynomial
$P_1(t)=\sum_j\gamma_jt^j$ this gives
\[
 \left|\EE_u P_1(C_{r,ab}(u))-\int P_1\,d\nu\right|
 \le\frac{10}{\sqrt R}\sum_j|\gamma_j|2^j.
\]
Taking the supremum over $r\in\cR$, $a\in\cA$ and $b\in\cB$, we get
\[
 \sup_{r,a,b}\left|\EE_u h(C_{r,ab}(u))-\int h\,d\nu\right|
 \le2\|h-P_1\|_\infty+\frac{10}{\sqrt R}\sum_j|\gamma_j|2^j.
\]
For fixed $P_1$ the last term tends to zero as $X\to\infty$.
Since $\|h-P_1\|_\infty$ can be made arbitrarily small, the supremum
is $o_G(1)$. We may now apply \eqref{eq:transfer} to the
nonnegative function $u\mapsto h(C_{r,ab}(u))$. By \eqref{eq:approx},
\begin{equation}\label{eq:sgnerr}
 \sup_{r,a,b}\EE_\Omega
 \bigl|\sgn(C_{r,ab}(U))-G(C_{r,ab}(U))\bigr|
 \le 2\int h\,d\nu+o_G(1)\le2\tau+o_G(1).
\end{equation}

In \eqref{eq:mean} take $F(n)=\sgn K(n)$. Replacing
$\sgn(C_{r,ab}(U))$ by $G(C_{r,ab}(U))$ and collecting the edges
with the same $M$ gives
\begin{align*}
 &\left|\frac1{W_X}\sum_n w_X(n)\sgn K(n)
       -\frac1E\sum_{M\in\cM}\EE_\Omega\mathcal B_G(M;U,V)\right|\\
 &\qquad\le\frac1E\sum_{(M,r,v,w)\in\cE}
      \EE_\Omega h(C_{r,ab}(U))
 \le 2\tau+o_G(1)
\end{align*}
by \eqref{eq:sgnerr}. On the other hand, \eqref{eq:bilinear} gives
\[
 \frac1E\sum_{M\in\cM}\EE_\Omega|\mathcal B_G(M;U,V)|
 \ll_G\frac{\log A}{\sqrt A}=o_G(1).
\]
Keeping $\tau$ and $G$ fixed and letting $X\to\infty$, we deduce that
\[
 \limsup_{X\to\infty}\frac1{W_X}
 \left|\sum_n w_X(n)\sgn K(n)\right|\le2\tau.
\]
Letting $\tau\downarrow0$ gives $\sum_n w_X(n)\sgn K(n)=o(W_X)$.
Hence for $\sigma=\pm1$,
\[
 \sum_{\sigma K(n)>0}w_X(n)
 =\frac12\sum_n w_X(n)(1+\sigma\sgn K(n))
 =\left(\frac12+o(1)\right)W_X.
\]
Together with \eqref{eq:positive} this proves \eqref{eq:signmass}.

\subsection{The largest weight and the size of the support}
We first bound the number of times a given $n$ occurs in
\eqref{eq:weight}. Fix an edge $(M,r,v,w)$ with $v=(a,t)$ and
$w=(b,s)$. If $n=rP_vP_w$, then $r<P_v<P_w$ by
Section~\ref{sec:construction}. Thus $P_v$ and $P_w$ must be the
two larger prime factors $P<Q$ of $n$, in that order.
Since $as-bt=d_r>0$ by \eqref{eq:det}, we have
\[
 \begin{pmatrix}a&t\\ b&s\end{pmatrix}
 \binom UV=\binom PQ
 \quad\Longrightarrow\quad
 U=\frac{sP-tQ}{d_r},\qquad V=\frac{aQ-bP}{d_r}.
\]
Each edge therefore gives at most one configuration for this $n$.
At most $E$ of the $NE$ pairs in \eqref{eq:weight} contribute to
$w_X(n)$. By \eqref{eq:tests} and $Y^2=\lfloor X\rfloor/R$, we obtain
\begin{equation}\label{eq:wmax}
 \max_n w_X(n)\le\frac{X}{N\log X}
 \le\frac{X D^{D L_D}L_x^D}{Y^2\log X}
 \ll\frac{R D^{D L_D}L_x^D}{\log X}.
\end{equation}
Since $L_D=\lceil\log_2 D\rceil$, it follows from \eqref{eq:growth} that
\[
 \log\bigl(R D^{D L_D}L_x^D\bigr)
 \ll\log R+D(\log D)^2+D\log L_x
 \ll L_x^{1/10}(\log L_x)^2=o(\log X).
\]

To bound the number of distinct $n$ in the support, we may count
all triples of primes satisfying the size conditions in \eqref{eq:shape}.
These conditions were proved in Section~\ref{sec:construction}, and
\eqref{eq:growth} gives $R\to\infty$, $R=X^{o(1)}$ and
$\log Y\sim\tfrac12\log X$. There are $O(R)$ choices for $r$ and,
by the prime number theorem, $O(Y/\log Y)$ choices for each of $P,Q$.
Hence
\[
 \#\supp w_X\ll R\left(\frac{Y}{\log Y}\right)^2
 \ll\frac{X}{(\log X)^2}.
\]
The largest weight is at least the average weight on the support, so
\[
 \max_n w_X(n)\ge\frac{W_X}{\#\supp w_X}\gg\log X.
\]
Together with \eqref{eq:wmax} this gives
$\log(\max_n w_X(n))/\log X\to0$. This proves \eqref{eq:max} and
completes the proof of Theorem~\ref{thm:main}.

\subsection{Sign changes for products of three primes}
\begin{proof}[Proof of Corollary~\ref{cor:sign}]
Put $c_0=10^{-13}$ and $c=c_0/6$. For $\sigma=\pm1$ let
\[
 \mathcal D_\sigma=\{n\in\supp w_X:\sigma K(n)\ge c\}.
\]
By \eqref{eq:positive} and \eqref{eq:abslow}, each sign contributes
at least $A_X/3\ge c_0 W_X/3$ to $A_X$ for all sufficiently large
$X$. The terms with $0<\sigma K(n)<c$ contribute at most $cW_X$.
For the remaining terms we use $|K(n)|\le8$ from \eqref{eq:crt}.
Thus
\[
 \frac{c_0}{3}W_X
 \le\sum_{\sigma K(n)>0}w_X(n)|K(n)|
 \le cW_X+8\sum_{n\in\mathcal D_\sigma}w_X(n),
\]
whence
\[
 \#\mathcal D_\sigma\max_n w_X(n)
 \ge\sum_{n\in\mathcal D_\sigma}w_X(n)\ge\frac{c_0}{48}W_X.
\]
For any fixed $\eta>0$, \eqref{eq:max} gives $\max_n w_X(n)\le X^{\eta/2}$
once $X$ is sufficiently large. Hence
\[
 \#\mathcal D_\sigma
 \ge\frac{c_0 X^{1-\eta/2}}{48\log X}\ge X^{1-\eta},
\]
since $X^{\eta/2}/\log X\to\infty$. Every $n\in\mathcal D_\sigma$
belongs to $\cT(X)$ and satisfies \eqref{eq:shape}. For $X=2^j$
we obtain both signs in each interval $(2^j,2^{j+1}]$ with $j$
sufficiently large. These intervals are disjoint.
\end{proof}

\section*{Acknowledgments}
This work was supported by National Natural Science Foundation of China (No. 12671012).

\section*{AI use}
AI tools are used for literature searches, mathematical discussions, proof checking, and language polishing.
We take full responsibility for the mathematical arguments, results,
and final text.


\begin{thebibliography}{99}
\bibitem{Deligne} P. Deligne,
\href{https://doi.org/10.1007/BF02684780}{La conjecture de Weil, II},
\emph{Publ. Math. Inst. Hautes Études Sci.} \textbf{52} (1980), 137--252.

\bibitem{ESS} H. El Abdalaoui, I. E. Shparlinski and R. S. Steiner,
\href{https://doi.org/10.1002/mana.202200480}{Chowla and Sarnak conjectures for Kloosterman sums},
\emph{Math. Nachr.} \textbf{297} (2024), no.~1, 209--228.

\bibitem{Ford} K. Ford,
\href{https://ford126.web.illinois.edu/sieve2023.pdf}{Sieve methods},
lecture notes, University of Illinois at Urbana-Champaign,
Spring 2023.

\bibitem{FKM} É. Fouvry, E. Kowalski and Ph. Michel,
\href{https://doi.org/10.1098/rsta.2014.0309}{A study in sums of products},
\emph{Philos. Trans. Roy. Soc. A} \textbf{373} (2015), no.~2040, 20140309.

\bibitem{FKMS} É. Fouvry, E. Kowalski, Ph. Michel and W. Sawin,
\href{https://doi.org/10.1090/conm/740/14903}{Lectures on applied $\ell$-adic cohomology},
in \emph{Analytic Methods in Arithmetic Geometry}, Contemp. Math. \textbf{740},
Amer. Math. Soc., Providence, RI, 2019, 113--195.
We use the numbering of \href{https://arxiv.org/abs/1712.03173v3}{arXiv:1712.03173v3}.

\bibitem{FMSigns} É. Fouvry and P. Michel,
\href{https://doi.org/10.4007/annals.2007.165.675}{Sur le changement de signe des sommes de Kloosterman},
\emph{Ann. of Math.} (2) \textbf{165} (2007), no.~3, 675--715.

\bibitem{HLZ} G. Hu, J. Liu and Y. Zhang,
\href{https://arxiv.org/abs/2612.24251v1}{Signs of Kloosterman sums on squarefree moduli with at most three prime factors},
preprint, arXiv:2612.24251v1 (2026).

\bibitem{JL} Y. Jiang and Y.-K. Lau,
\href{https://arxiv.org/abs/2610.10372v1}{Mixed moments of arithmetic functions and Kloosterman sums},
preprint, arXiv:2610.10372v1 (2026).

\bibitem{KatzExp} N. M. Katz,
\href{https://numdam.org/issues/AST_1980__79__1_0/}{\emph{Sommes exponentielles}},
Astérisque \textbf{79}, Société Mathématique de France, Paris, 1980.

\bibitem{Katz} N. M. Katz,
\href{https://web.math.princeton.edu/~nmk/Katz-GKM.pdf}{\emph{Gauss Sums, Kloosterman Sums, and Monodromy Groups}},
Annals of Mathematics Studies \textbf{116}, Princeton University Press,
Princeton, NJ, 1988.

\bibitem{Kloosterman} H. D. Kloosterman,
\href{https://doi.org/10.1007/BF02564120}{On the representation of numbers in the form $ax^2+by^2+cz^2+dt^2$},
\emph{Acta Math.} \textbf{49} (1927), 407--464.

\bibitem{LZ} H. Li and M. Zhong,
\href{https://arxiv.org/abs/2611.12500v1}{Horizontal estimates for Kloosterman sums under Hecke eigenvalue constraints},
preprint, arXiv:2611.12500v1 (2026).

\bibitem{LZThree} H. Li and M. Zhong,
\href{https://arxiv.org/abs/2612.05087v1}
{Quantitative three-point oscillations of
Kloosterman sums with semiprime moduli},
preprint, arXiv:2612.05087v1 (2026).

\bibitem{Liu} Y. Liu,
\href{https://hexagonmath.org/2611.00910v1}{Sign changes of Kloosterman sums on moduli with at most three prime factors},
preprint, Hexagon:2611.00910v1 (2026).

\bibitem{Matomaki} K. Matomäki,
\href{https://doi.org/10.24033/bsmf.2609}{A note on signs of Kloosterman sums},
\emph{Bull. Soc. Math. France} \textbf{139} (2011), no.~3, 287--295.

\bibitem{MX} K. Matomäki and P. Xi,
\href{https://arxiv.org/abs/2612.24239v1}{Sign changes of Kloosterman sums},
preprint, arXiv:2612.24239v1 (2026).

\bibitem{Michel} P. Michel,
\href{https://infoscience.epfl.ch/server/api/core/bitstreams/8661ccea-c15b-458e-aff7-89d32786f084/content}{Autour de la conjecture de Sato-Tate pour les sommes de Kloosterman I},
\emph{Invent. Math.} \textbf{121} (1995), 61--78.

\bibitem{Poincare} H. Poincaré,
\href{https://doi.org/10.5802/afst.275}{Fonctions modulaires et fonctions fuchsiennes},
\emph{Ann. Fac. Sci. Toulouse Math.} (3) \textbf{3} (1911), 125--149.

\bibitem{Sivak} J. Sivak-Fischler,
\href{https://doi.org/10.24033/bsmf.2568}{Crible asymptotique et sommes de Kloosterman},
\emph{Bull. Soc. Math. France} \textbf{137} (2009), no.~1, 1--62.

\bibitem{TT} T. Tao and J. Teräväinen,
\href{https://doi.org/10.4171/JEMS/1404}{Quantitative bounds for Gowers uniformity of the Möbius and von Mangoldt functions},
\emph{J. Eur. Math. Soc.} \textbf{27} (2025), no.~4, 1321--1384.

\bibitem{Weil} A. Weil,
\href{https://doi.org/10.1073/pnas.34.5.204}{On some exponential sums},
\emph{Proc. Natl. Acad. Sci. USA} \textbf{34} (1948), no.~5, 204--207.

\bibitem{XiTen} P. Xi,
\href{https://doi.org/10.1007/s00605-014-0653-z}{Sign changes of Kloosterman sums with almost prime moduli},
\emph{Monatsh. Math.} \textbf{177} (2015), no.~1, 141--163.

\bibitem{XiSeven} P. Xi,
\href{https://doi.org/10.1093/imrn/rnw276}{Sign changes of Kloosterman sums with almost prime moduli. II},
\emph{Int. Math. Res. Not. IMRN} (2018), no.~4, 1200--1227.
\href{https://doi.org/10.1093/imrn/rnaa179}{Corrigendum},
\emph{ibid.} (2022), no.~1, 556--574.

\bibitem{XiMoments} P. Xi,
\href{https://arxiv.org/abs/2610.11083v1}{Horizontal moments of Kloosterman sums and a density version of sieves},
preprint, arXiv:2610.11083v1 (2026).

\bibitem{Xiao} Y. Xiao,
\href{https://arxiv.org/abs/2607.10862}{Kloosterman sign changes with moduli having at most five prime factors},
preprint, arXiv:2607.10862 (2026).

\bibitem{XiaoLi} Y. Xiao and H. Li,
\href{https://arxiv.org/abs/2609.24255v2}{Selberg sieve weights and sign changes of Kloosterman sums. II. Square-free moduli with at most four prime factors},
preprint, arXiv:2609.24255v2 (2026).

\bibitem{ZhangZhong} T. Zhang and M. Zhong,
\href{https://arxiv.org/abs/2411.13170v2}{Sign changes of Kloosterman sums with moduli having at most six prime factors},
preprint, arXiv:2411.13170v2 (2026).
\end{thebibliography}
\end{document}